\documentclass[11pt,reqno]{amsart}

\usepackage{mathtools}
\usepackage{txfonts}
\usepackage{amsthm,amsmath,amsfonts,amssymb,graphicx,
	color,bm,amscd}
\usepackage[colorlinks=true,linkcolor=blue,citecolor=blue,urlcolor=blue]{hyperref}
\usepackage{calc}
\usepackage{mathrsfs}
\usepackage{xcolor}

\newif\ifrevision
\revisiontrue

\usepackage{lineno}
\usepackage[numbers,sort&compress]{natbib}
\usepackage[T1]{fontenc}
\allowdisplaybreaks

\newcommand{\R}{\ensuremath{\mathbb{R}}}
\newcommand{\C}{\ensuremath{\mathbb{C}}}
\newcommand{\N}{\ensuremath{\mathbb{N}}}

\newcommand{\Z}{\ensuremath{\mathbb{Z}}}
\newcommand{\E}{\mathcal{E}}
\newcommand{\X}{\mathcal{X}}
\newcommand{\Y}{\mathcal{Y}}
\newcommand{\W}{\mathcal{W}}
\newcommand{\sgn}{\operatorname{sgn}}
\newcommand{\ord}{\operatorname{ord}}

\newtheorem {theorem} {Theorem}
\newtheorem {proposition} [theorem] {Proposition}
\newtheorem {corollary} [theorem] {Corollary}
\newtheorem {lemma} [theorem] {Lemma}

\newtheorem {remark} {Remark}

\newtheorem {example} {Example}

\makeatletter
\let\@affiliations\@empty
\newcommand{\affiliations}[1]{%
	\gdef\@affiliations{#1}%
}
\def\@setauthors{%
	\begingroup
	\def\thanks{\protect\thanks@warning}%
	\trivlist
	\centering
	\footnotesize \@topsep30\p@\relax
	\advance\@topsep by -\baselineskip
	\item\relax
	{\normalfont\normalsize\authors\par}%
	\ifx\@affiliations\@empty
	\else
	\vskip 4pt
	{\normalfont\footnotesize\@affiliations\par}%
	\fi
	\ifx\@empty\contribs
	\else
	,\penalty-3 \space \@setcontribs
	\@closetoccontribs
	\fi
	\endtrivlist
	\endgroup
}
\makeatother

\begin{document}
	
	\title
	[Algebraic limit cycles of polynomial systems]
	{Algebraic limit cycles of polynomial systems with homogeneous nonlinearities and a star node}
	
	\author[H. Chen, L. Fang, X. Zhang]
	{Hebai Chen$^1$, Langtao Fang$^{1,*}$, Xiang Zhang$^2$}
	
	\affiliations{
		$^1$School of Mathematics and Statistics, HNP-LAMA, Central South University, Changsha 410083, P. R. China\\
		$^2$School of Mathematical Sciences, Shanghai Jiao Tong University, Shanghai 200240, P. R. China
	}

	\begin{abstract}
    We study planar polynomial differential systems with linear part $\lambda E$ ($\lambda\neq 0$) and homogeneous nonlinearities of degree $n>1$. Although these systems form a special class, their dynamics are not yet fully characterized. When $n$ is odd and the angular coefficient never vanishes, we establish two equivalent criteria for the existence of an algebraic limit cycle. The first requires that an associated first-order linear differential equation admit a real rational solution $R$ satisfying $R(0)>0$, while the second is formulated in terms of two coprime positive definite homogeneous polynomials. Consequently, we classify all cubic systems in this family admitting an algebraic limit cycle. Each normal form has a unique hyperbolic algebraic limit cycle whose defining polynomial is irreducible over $\mathbb{C}$ and has degree $2k+2$, where $k$ is a nonnegative integer. For any fixed odd $n\geq 3$ and nonzero $\lambda$, the possible degrees of algebraic limit cycles in this family are precisely the positive even integers that either divide $n-1$ or exceed it. In particular, algebraic limit cycles in this cubic family can have any positive even degree. Thus the degrees of algebraic limit cycles of planar cubic polynomial systems are unbounded.

		
	\end{abstract}
	
	\date{}
	\dedicatory{}
	\maketitle
	
	\begingroup
	\renewcommand{\thefootnote}{}
	\footnotetext{%
		\noindent *\ Corresponding author\\
		\hspace*{1.6em}\textit{E-mail address:}
		chen\_hebai@csu.edu.cn (H. Chen),
		fang\_langtao@csu.edu.cn (L. Fang),
		xzhang@sjtu.edu.cn (X. Zhang).}
	\endgroup
	
	\section{Introduction and main results}

    Consider the real planar polynomial differential system
    \begin{equation}\label{eq:general-system}
        \dot{x}=P(x,y),\qquad \dot{y}=Q(x,y),
    \end{equation}
    where $P,Q\in\mathbb{R}[x,y]$ and the dot denotes differentiation with respect to the time $t$. The degree of the system is \(d=\max\{\deg P,\deg Q\},\) and its associated polynomial vector field is
    \begin{align*}
        \mathcal{X}=P(x,y)\frac{\partial}{\partial x}+Q(x,y)\frac{\partial}{\partial y}.
    \end{align*}
    Recall that a point $(x_0,y_0)$ is an equilibrium of system \eqref{eq:general-system} if $P(x_0,y_0)=Q(x_0,y_0)=0$. Throughout this paper, a periodic orbit (or closed orbit) refers to the trajectory of a nonconstant periodic solution. Equilibria, homoclinic loops, and singular closed orbits consisting of equilibria and their connecting trajectories are excluded from this definition.

    A limit cycle \(\gamma\) of system \eqref{eq:general-system} is a periodic orbit that is isolated in its neighborhood among all periodic orbits of the system. It is called algebraic if there exists a nonzero polynomial \(F\in\mathbb{R}[x,y]\) such that $\gamma\subset\{F=0\}$. The degree of an algebraic limit cycle $\gamma$ is defined as the degree of the unique irreducible invariant algebraic curve containing it. Since $\gamma$ is analytic, at least one irreducible factor $F_0$ of $F$ in $\C[x,y]$ vanishes identically on $\gamma$. Any polynomial vanishing on $\gamma$ has infinitely many common zeros with $F_0$ and is therefore divisible by $F_0$ by~\cite[\S~1.6, Proposition~2]{fulton1969}. Since $\gamma\subset\R^2$, the conjugate polynomial $\overline{F_0}$ also vanishes on $\gamma$. Moreover, differentiating $F_0=0$ along $\gamma$ gives $\X F_0=0$ on $\gamma$. Hence $F_0\mid\overline{F_0}$ and $F_0\mid\X F_0$. Thus $F_0$ is unique up to a nonzero constant factor and can be chosen to have real coefficients. The curve $F_0=0$ is invariant, and $\deg\gamma=\deg F_0$. Equivalently, $\deg\gamma$ is the least degree of a nonzero real polynomial vanishing on $\gamma$. For surveys of algebraic limit cycles in planar polynomial systems and discussions of the related open problems, see \cite{L-2008-BASM,LZ-2021-EM,L-2025-IJBC}.

    The problem of bounding the degrees of irreducible invariant algebraic curves of a polynomial vector field is commonly known as the Poincar\'e problem~\cite{Carnicer-1994, L-2008-BASM}. A weaker version of this problem arises naturally when we restrict our attention to invariant algebraic curves containing limit cycles. How large can the degree of an algebraic limit cycle be in a polynomial system of fixed degree? Chavarriga and Grau~\cite[Problem~4.1]{CG-2003-SCI} asked whether this degree can be arbitrarily large. For cubic systems, Llibre and Zhao~\cite{LZ-2007-JPA} constructed algebraic limit cycles of degrees four, five, and six, and exhibited a cubic system with two algebraic limit cycles of degree four. They also asked for the maximum possible degree of an algebraic limit cycle in a cubic system~\cite[Open Question~2(i)]{LZ-2007-JPA}. See also~\cite[Open Problems~3(i)]{L-2008-BASM}. We answer this question by exhibiting a subfamily of cubic systems of the form~\eqref{eq:general-system} in which algebraic limit cycles of every positive even degree occur. Hence the degrees of algebraic limit cycles are unbounded even within this subfamily.

    A related question concerns the number of algebraic limit cycles. Let $A(n)$ denote the supremum of this number over all real planar polynomial differential systems of degree $n$. Determining $A(n)$ is a restricted version of the second part of Hilbert's sixteenth problem~\cite{LRS-2010-JDE,Z-2011-JDE}. Its value remains unknown even for $n=3$. Under geometric assumptions on invariant algebraic curves, Llibre et al.~\cite{LRS-2010-JDE,LRS-2011-JDE} established bounds for the number of algebraic limit cycles. Zhang~\cite{Z-2011-JDE} extended these results to systems with either nodal invariant algebraic curves, or non-dicritical invariant algebraic curves under some restriction.

    For quadratic systems, the following results on the existence of algebraic limit cycles are known. Qin~\cite{Q-1958-AMS} proved the uniqueness of the limit cycle under the assumption that an algebraic limit cycle of degree two exists. In three papers published between 1970 and 1979, Evdokimenko~\cite{Evdokimenco1,Evdokimenco2,Evdokimenco3} proved that quadratic systems have no algebraic limit cycles of degree three. See also Shen~\cite{Shen1991}. Chavarriga et al.~\cite{CLM-2001} provided a short proof of Evdokimenko's result via algebraic geometry. Zhang~\cite{Z-2003-SCA} extended this nonexistence result to holomorphic foliations of degree two on $\mathbb{CP}^2$, which in affine coordinates may be represented by cubic polynomial differential systems with all points at infinity being equilibria. It took about forty years to complete the classification of quartic algebraic limit cycles. Yablonskii~\cite{Y-1966-DE} obtained the first class in 1966, and Filiptsov~\cite{F-1973-DE} obtained the second in 1973. Finally, in 2004, Chavarriga et al.~\cite{CLS-2004-JDE} completed the classification (Chavarriga had found the third class in a preprint in 1999), obtaining a total of four classes of algebraic limit cycles of degree four. The uniqueness of the limit cycle in the presence of an algebraic limit cycle of degree four was proved by Chavarriga et al.~\cite{CGL-2001-JMAA}. For algebraic limit cycles of degree greater than four, there were only scattered results. For instance, Christopher et al.~\cite{CLS-2005-JMAA} constructed examples of degrees five and six. For further results and detailed information, see, e.g., \cite{AFL-2021-AM,CG-2006-PJM,CGL-2001-JMAA,L-2025-IJBC,LS-2006-JDE,LV-2018-PEMS}.

    For cubic systems, Chen et al.~\cite{CWZ-2024-JDE} established a necessary and sufficient condition for the existence of algebraic limit cycles in a hybrid van der Pol-Rayleigh oscillator by classifying its irreducible invariant algebraic curves. In a related direction, Chen et al.~\cite{CFZ-2025-AM} completed the classification of invariant algebraic curves, and hence algebraic limit cycles for a four-parameter family of Rayleigh-Li\'enard systems. For further results on cubic systems with homogeneous nonlinearities and on circular limit cycles, see e.g.~\cite{GLV-2018-ANS,WTZ-2025-JDCS,WZ-2025-QTDS}.

    A nonconstant polynomial \(F\in\mathbb{R}[x,y]\) defines an invariant algebraic curve \(F=0\) of system~\eqref{eq:general-system} if there exists a polynomial \(K\in\mathbb{R}[x,y]\) such that
    \begin{equation}\label{eq:invariant-algebraic-curve}
        \mathcal{X}F=PF_x+QF_y=KF,
    \end{equation}
    where \(K\) is called the cofactor and \(F\) a Darboux polynomial. In fact, this condition is also necessary for an irreducible invariant algebraic curve, see, e.g.,~\cite{Z-2017-DM}. Equation~\eqref{eq:invariant-algebraic-curve} implies that \(K\) has degree at most \(d-1\) and that the vector field is tangent to $F=0$ at every nonsingular point. In general, the real zero set of \(F\) may contain several connected components, singularities, or isolated real points. A smooth compact connected component of a real algebraic curve is usually called an oval. The existence of an oval on an invariant algebraic curve does not by itself imply the existence of an algebraic limit cycle. One must also verify that the vector field has no equilibria on the oval and that the resulting periodic orbit is isolated.

    Invariant algebraic curves and their cofactors play a central role in Darboux integrability~\cite{CLN-1991-AIF,CGGL-2003-JDE,ChL-2001-JDE,CL-1999-QTDS,CLPZ-2002-JPA,D-1878-BSM,J-1979-LNM,Z-2003-SCA,Z-2017-DM} and in the qualitative theory of polynomial vector fields~\cite{C-1994-PRSEA,CLPW-2007-PRSEA,CLP-2007-PJM,DLA-2006-QTPS,LZ-2009-JDE,S-1993-TAMS}. For the relation with algebraic, elementary and Liouvillian integrability together with inverse integrating factors, see~\cite{C-1999-EJDE, GG-2010-QTDS, PS-1983-TAMS, S-1992-TAMS, S-1993-TAMS}.

    In this paper, we consider the polynomial differential system
    \begin{equation}\label{sys}
    \dot x=\lambda x+P_n(x,y),\qquad
    \dot y=\lambda y+Q_n(x,y),\qquad
    \lambda\in\mathbb{R}\setminus\{0\},\quad n>1,
    \end{equation}
    where $P_n,Q_n\in\mathbb{R}[x,y]$ are homogeneous polynomials of degree $n$. We assume that $P_n$ and $Q_n$ are not both zero and allow them to have common factors. The linearization at the origin is $\lambda E$, where $E$ denotes the $2\times 2$ identity matrix. Thus the origin is a star node, stable for $\lambda<0$ and unstable for $\lambda>0$. Systems of this form are known as Darboux-type systems. Bendjeddou et al.~\cite{BLS-2013-JDE} established their Darboux integrability and studied the existence of periodic orbits. Subsequent works examined their qualitative dynamics and global phase portraits, see for instance \cite{ACL-2024-RMS,ACL-2026-MC}. Gin\'e and Llibre~\cite{GL-2005-JDE} considered homogeneous nonlinearities with an additional rotation term in the linear part. For more general nonlinearities, Braga et al.~\cite{BDLM-2025-JDE} constructed systems with arbitrarily many limit cycles surrounding a star node.

    Volokitin and Cheresiz~\cite{CV-2021-EJQTDE,VC-2020-SEMI,VC-2023-SEMI} studied algebraic limit cycles of Darboux-type systems. They asserted that every algebraic limit cycle has degree two, first for cubic systems in~\cite[Proposition~1]{VC-2020-SEMI} and then for arbitrary $n$ in~\cite[Theorem~2.1(7)]{CV-2021-EJQTDE} and \cite[Theorem~1(6)]{VC-2023-SEMI}. Example~\ref{example-6} in section \ref{sec-examples} gives a cubic system with an irreducible quartic limit cycle, disproving these three assertions.

    The arguments in~\cite{CV-2021-EJQTDE,VC-2020-SEMI} normalize the constant term of the defining polynomial to one. This assumption is not justified in general, since a limit cycle avoiding the origin may lie on an irreducible algebraic curve that also contains the origin as an isolated real point. The proof of~\cite[Theorem~2.1]{CV-2021-EJQTDE} also assumes that all zeros of the radial polynomial are positive. Example~\ref{ex:alc-gap} in section \ref{sec-examples} shows that this can fail even when the constant term is one. The revised argument in~\cite{VC-2023-SEMI} assumes that every zero $R$ of the radial polynomial in $R=r^2$ arises from a solution $\rho=r^{n-1}$ of equation~(7) in that paper through $R=\rho^{2/(n-1)}$. For $n=3$, the root branch $R(\theta)\equiv 0$ in Example~\ref{example-6} corresponds to the origin, where the polar angle is undefined, and does not solve equation~(7) of~\cite{VC-2023-SEMI}.

    We address two questions for system~\eqref{sys}. How can we determine whether a given system admits an algebraic limit cycle and, if so, compute its degree? For fixed $n$, which degrees of algebraic limit cycles can occur as the homogeneous terms vary? We first give a criterion for algebraicity and a formula for the degree. We then classify the cubic systems in this family admitting algebraic limit cycles. Their normal forms described below provide the construction needed to realize every even degree greater than $n-1$ for each odd $n\geq3$. We also show that the possible degrees not exceeding $n-1$ are precisely the positive even divisors of $n-1$.

    For convenience, we introduce the notation
\[
    \mathcal{E}=x\partial_x+y\partial_y,\qquad
    \mathcal{Y}=P_n\partial_x+Q_n\partial_y,\qquad
    \mathcal{X}=\lambda\mathcal{E}+\mathcal{Y},
\]
and define
\[
    p(s)=P_n(1,s),\qquad
    q(s)=Q_n(1,s),\qquad
    h(s)=q(s)-sp(s).
\]
For $\theta\in\mathbb{R}$, set
\begin{equation}\label{fg-def}
\begin{aligned}
    f(\theta)
    &=\cos\theta P_n(\cos\theta,\sin\theta)
      +\sin\theta Q_n(\cos\theta,\sin\theta),\\
    g(\theta)
    &=\cos\theta Q_n(\cos\theta,\sin\theta)
      -\sin\theta P_n(\cos\theta,\sin\theta).
\end{aligned}
\end{equation}
A homogeneous polynomial is called positive definite if it is strictly positive on $\R^2\setminus\{(0,0)\}$. Positive constants are included. On the chart $x\ne0$, introduce the slope variable $s=y/x$ and set $z=x^{n-1}$. System~\eqref{sys} then becomes
\begin{equation}\label{slope}
    \dot s=zh(s),\qquad
    \dot z=(n-1)\lambda z+(n-1)p(s)z^2.
\end{equation}
On any orbit segment on which $x\ne0$ and $h(s)\ne0$, we have $\dot s=zh(s)\ne0$. Taking $s$ as the independent variable and writing $z=R(s)$, we get from \eqref{slope} that  
\begin{equation}\label{rational}
    h(s)R'(s)-(n-1)p(s)R(s)=(n-1)\lambda,
\end{equation}
where the prime denotes differentiation with respect to $s$, and $R(s)$ is the unknown function describing the orbit in the slope coordinate $s$. We shall be concerned with the existence of real rational solutions of equation \eqref{rational}. In what follows, we say that a rational function $R=A/B$ is in reduced form if $A$ and $B$ are two coprime polynomials.
	
The main results of this paper are the following.

\begin{theorem}\label{general}
Suppose that system~\eqref{sys} admits a limit cycle $\gamma$. Then $n$ is odd, $g$ is nowhere zero, and the following statements are equivalent:
\begin{enumerate}
    \item[(i)] $\gamma$ is an algebraic limit cycle.

    \item[(ii)] Equation~\eqref{rational} admits a real rational solution $R(s)$.

    \item[(iii)] There exist an integer $k\geq0$ and coprime positive definite homogeneous polynomials $A_{2k}(x,y)$ and $B_{2k+n-1}(x,y)$ of degrees $2k$ and $2k+n-1$ respectively satisfying
    \begin{equation}\label{positive}
        B_{2k+n-1}\mathcal{Y} A_{2k}
        -A_{2k}\mathcal{Y} B_{2k+n-1}
        =(n-1)\lambda B_{2k+n-1}^2.
    \end{equation}
\end{enumerate}
Moreover, whenever these conditions hold, the real rational solution of~\eqref{rational} is unique. 
Write it in reduced form as $R=A/B$, choosing $A$ and $B$ so that $A,B>0$ on $\mathbb R$. Then
\[
    \deg A=2k,\qquad \deg B=2k+n-1.
\]
The homogeneous polynomials in \textup{(iii)} may be chosen as
\[
    A_{2k}(x,y)=x^{2k}A(s),\qquad
    B_{2k+n-1}(x,y)=x^{2k+n-1}B(s).
\]
These homogenizations are well defined on the whole plane, and the pair $(A_{2k},B_{2k+n-1})$ is unique up to a common positive constant factor. The limit cycle is precisely
\[
    \gamma=\{(x,y)\in\mathbb R^2:
    B_{2k+n-1}(x,y)-A_{2k}(x,y)=0\}
    \setminus\{(0,0)\}.
\]
\end{theorem}

By Theorem~\ref{general}, a given limit cycle of a cubic system of the form~\eqref{sys} is algebraic if and only if equation~\eqref{rational} admits a real rational solution. We write $\N=\{0,1,2,\ldots\}$ and $\Z_{+}=\{1,2,\ldots\}$. Two systems are linearly equivalent over $\R$ if an invertible real linear change of coordinates transforms one into the other without changing the time variable.

\begin{theorem}\label{cubic}
System~\eqref{sys} with $n=3$ has an algebraic limit cycle if and only if it is linearly equivalent over $\mathbb{R}$ to
\begin{equation}\label{normal}
    \dot u=\lambda u+uF_k-vG,\qquad
    \dot v=\lambda v+vF_k+uG,
\end{equation}
where
\[
F_k=c(u^2+v^2)-2kbuv, \qquad
G=(a+b)u^2+(a-b)v^2,
\]
and
\begin{equation}\label{parameters}
    k\in\N,\qquad
    a>b\geq0,\qquad
    \lambda c<0,\qquad
    b=0\Longrightarrow k=0.
\end{equation}
For each such system, there is a unique positive definite homogeneous polynomial $A_{2k}(u,v)$ of degree $2k$ satisfying
\begin{equation}\label{construction}
\bigl((b-a)v\partial_u+(a+b)u\partial_v-2c\bigr)
A_{2k}=2\lambda (u^2+v^2)^k.
\end{equation}
The system has a unique hyperbolic limit cycle
\begin{align*}
    \gamma_k=\left\{(u,v)\in\mathbb R^2:\Phi_k(u,v)=0\right\}\setminus\{(0,0)\},
    \qquad
    \Phi_k(u,v)=(u^2+v^2)^{k+1}-A_{2k}(u,v).
\end{align*}
Moreover, $\Phi_k$ is irreducible over $\mathbb C$, so $\deg\gamma_k=\deg\Phi_k=2k+2$.
\end{theorem}

Theorem~\ref{cubic} provides a complete classification of cubic systems of the form~\eqref{sys} admitting algebraic limit cycles up to real linear equivalence. The case $k=0$ corresponds to ellipses, while $k\geq1$ yields all even degrees greater than two. Different triples $(a,b,c)$ may give rise to linearly equivalent systems, but the degree of the limit cycle uniquely determines the integer $k$ through
\[
    k=\frac{\deg\gamma_k-2}{2}.
\]

The following corollary follows directly from Theorem~\ref{cubic}.

\begin{corollary}
For each $k\in\N$, there exists a planar cubic polynomial system of the form~\eqref{sys} with a unique limit cycle, which is hyperbolic and algebraic of degree $2k+2$. Consequently, the degrees of algebraic limit cycles of planar cubic polynomial systems are unbounded.
\end{corollary}

This answers the question on the maximum degree posed in \cite[Open Question~2(i)]{LZ-2007-JPA} and~\cite[Open Problems~3(i)]{L-2008-BASM}.

For fixed $n$ and $\lambda\in\R\setminus\{0\}$, let $\mathcal D_n(\lambda)$ denote the set of possible degrees of algebraic limit cycles of system~\eqref{sys} as $P_n$ and $Q_n$ vary over real homogeneous polynomials of degree $n$, not both zero. The following theorem determines $\mathcal D_n(\lambda)$ and answers Problem~4.1 in~\cite{CG-2003-SCI} for every odd $n\geq 3$.

\begin{theorem}\label{thm:alc-degrees}
For every odd $n\geq3$ and every fixed $\lambda\neq0$,
\[
 \mathcal D_n(\lambda)=
 \{m\in 2\Z_{+}:\,m\mid n-1\}
 \,\cup\,\{n-1+2k:\,k\in\Z_{+}\}.
\]
For each $m\in\mathcal D_n(\lambda)$, there exists a system of the form~\eqref{sys} of degree exactly $n$ whose only periodic orbit is a hyperbolic algebraic limit cycle of degree $m$. Moreover, for any algebraic limit cycle $\gamma$ of system~\eqref{sys}, the irreducible invariant algebraic curve containing $\gamma$ passes through the origin if and only if $\deg\gamma>n-1$.
\end{theorem}

Thus $\mathcal D_3(\lambda)=\mathcal D_5(\lambda)=2\Z_{+}$. The first gap occurs at $n=7$, where $\mathcal D_7(\lambda)=2\Z_{+}\setminus\{4\}$. In particular, a quartic algebraic limit cycle can occur for $n=5$ but not for $n=7$. More generally, $n-3\notin\mathcal D_n(\lambda)$ for every odd $n\geq7$, since $n-3$ does not divide $n-1$. For $n=9,11,13$, the excluded positive even degrees form the sets $\{6\}$, $\{4,6,8\}$ and $\{8,10\}$, respectively.

Section~\ref{sec-prelim} collects some preliminary results.
In Section~\ref{sec-first} we prove Theorem~\ref{general}, derive
a formula for the degree of an algebraic limit cycle and give a
finite test for algebraicity. Section~\ref{sec-second} establishes
the cubic classification in Theorem~\ref{cubic}.
Section~\ref{sec:alc-degrees} proves Theorem~\ref{thm:alc-degrees}.
Section~\ref{sec-examples} exhibits some examples.

	\section{Preliminaries}\label{sec-prelim}

    We first recall the reduction of the orbit equation and the obstruction to periodic orbits for even $n$. In polar coordinates $x=r\cos\theta$, $y=r\sin\theta$, system~\eqref{sys} becomes
    \begin{align*}
    \dot r=\lambda r+f(\theta)r^n,\qquad
    \dot\theta=g(\theta)r^{n-1},
    \end{align*}
    where $f$ and $g$ are defined in~\eqref{fg-def}. As we shall show, the existence of a closed orbit implies that $g(\theta)\ne0$ for all $\theta\in\R$. In this circumstance, taking $\theta$ as the independent variable and setting $\rho=r^{n-1}$ yields the linear differential equation
    \begin{equation}\label{rho}
    \frac{d\rho}{d\theta}
    =\frac{(n-1)f(\theta)}{g(\theta)}\rho
    +\frac{(n-1)\lambda}{g(\theta)}.
    \end{equation}

    {This reduction was used in~\cite{BLS-2013-JDE} and, in a more general setting, in~\cite[Eq.~(4)]{CGP-1997-CJM}. Here we study the algebraic properties of the periodic solutions of~\eqref{rho}.

    It follows from~\cite[Proposition~4(iii)]{CGP-1997-CJM} that every periodic orbit of system~\eqref{sys} surrounds the origin. For results on the existence and uniqueness of limit cycles, see~\cite[Theorem~2]{BLS-2013-JDE}, \cite[Theorem~3]{GYZ-2015-JDE}, \cite[Theorem~2.1]{CV-2021-EJQTDE} and \cite[Theorem~4.1]{ACL-2026-MC}. We include a short proof of the following lemma for completeness.}
	
	\begin{lemma}\label{angle}
    Every closed orbit of system \eqref{sys} surrounds the origin. If a closed orbit exists, then $n$ is odd and $g$ is nowhere zero. Suppose now that $g$ is nowhere zero and set
    \begin{align*}
        \sigma=\sgn g(\theta),\qquad I=\int_0^{2\pi}\frac{f(\theta)}{g(\theta)}\,d\theta.
    \end{align*}
    Then system \eqref{sys} admits a closed orbit if and only if \(\lambda\sigma I<0.\) Whenever this condition is satisfied, the closed orbit is unique.
	\end{lemma}

    \begin{proof}
    {Let $\gamma$ be a closed orbit of system~\eqref{sys}. As noted above, $\gamma$ surrounds the origin and hence meets every ray from it. If $g(\theta_0)=0$ for some $\theta_0$, the ray $\theta=\theta_0$ would be invariant and could not intersect $\gamma$ by uniqueness of solutions. Thus $g$ is nowhere zero. Since $\dot\theta=g(\theta)r^{n-1} \neq0$ for $r>0$, the origin is the unique equilibrium. Finally, the identity $g(\theta+\pi)=(-1)^{n+1}g(\theta)$ implies that $n$ is odd.}

    Suppose that system~\eqref{sys} admits a closed orbit. Then equation~\eqref{rho} has a positive $2\pi$-periodic solution $\rho$. Dividing~\eqref{rho} by $(n-1)\rho$ and integrating the resulting equation over one period yields
    \[
    0=I+\lambda\int_0^{2\pi}\frac{d\theta}{g(\theta)\rho(\theta)}.
    \]
    Consequently,
    \[
    \lambda\sigma I=-\lambda^2\int_0^{2\pi}\frac{d\theta}{|g(\theta)|\rho(\theta)}<0.
    \]
    Conversely, if $\lambda\sigma I<0$, the existence of a limit cycle follows directly from~\cite[Theorem~2]{BLS-2013-JDE}, since $n$ is odd, $g$ is nowhere zero and the origin is the unique equilibrium.

    Finally, the difference $w$ of any two $2\pi$-periodic solutions of~\eqref{rho} satisfies
    \[
    w(2\pi)=e^{(n-1)I}w(0).
    \]
    Since $I\neq0$, periodicity implies $w(0)=0$ and hence $w\equiv0$. This proves uniqueness of the closed orbit.
    \end{proof}

    To study the algebraicity of periodic orbits, we rewrite system~\eqref{sys} in the slope coordinate $s=y/x$. This reduction leads to a first-order linear differential equation and relates the angular condition to the real zeros of a polynomial.

    \begin{lemma}\label{reduction}
    On each of the half-planes $x>0$ and $x<0$, the coordinates $s=y/x$ and $z=x^{n-1}$ transform system~\eqref{sys} into~\eqref{slope}. On any orbit segment on which $h(s)\ne0$, we may use $s$ as the independent variable and obtain~\eqref{rational} by writing $z=R(s)$ and eliminating time. Moreover, $g(\theta)\ne0$ for all $\theta\in\R$ if and only if
    \[
    \deg h=n+1,\qquad h(s)\ne0
    \quad\text{for all }s\in\mathbb{R}.
    \]
    \end{lemma}
	
	\begin{proof}
    By the homogeneity of $P_n$ and $Q_n$, we have $P_n=x^np(s)$ and $Q_n=x^nq(s)$. A direct calculation yields \eqref{slope}. For $\cos\theta\ne0$, we have
    \[
    g(\theta)=\cos^{n+1}\theta\,h(\tan\theta).
    \]
    Consequently, $g$ is nonvanishing in all nonvertical directions if and only if $h$ has no real zeros.

    Let $p_n$ denote the coefficient of $s^n$ in $p(s)$. Then
    \[
    [s^{n+1}]h=-p_n=g(\pi/2),
    \]
    where $[s^{n+1}]h$ denotes the coefficient of $s^{n+1}$ in $h(s)$. Consequently, $g$ is nonvanishing in the vertical directions if and only if $\deg h=n+1$.
	\end{proof}
	
	\begin{remark}
    For even $n$, system~\eqref{sys} has no periodic orbits surrounding the origin, as proved in \textup{\cite[Theorem~2(a)]{BLS-2013-JDE}}. In particular, the quadratic case is already covered by this result and is not considered further here.
	\end{remark}

    {The following lemma is a direct consequence of \cite[Theorem~2.1 and Remark~2.2(i)]{BGV-2019-JMAA} in the continuous-time case. We include a short proof for completeness.

	\begin{lemma}\label{periodic}
    Let $a(\theta)$ and $b(\theta)$ be continuous $L$-periodic functions, with $b(\theta)\neq0$ for all $\theta\in\R$. Then every real $L$-periodic solution of
    \[
    y'=a(\theta)y+b(\theta)
    \]
    has no zeros, and there exists at most one such solution.
	\end{lemma}
	
	\begin{proof}
    Let $y(\theta)$ be an $L$-periodic solution. By the variation of constants formula and the periodicity of $a(\theta)$ and $y(\theta)$, we have
    \[
    \left(1-e^{\int_0^L a(t)\,dt}\right)y(\theta)
    =\int_\theta^{\theta+L}
    b(s)e^{\int_s^{\theta+L}a(t)\,dt}\,ds.
    \]
    Since $b(\theta)\neq0$ for all $\theta\in\R$, the right-hand side never vanishes. Thus both $y(\theta)$ and its coefficient are nonzero, and the identity uniquely determines $y(\theta)$ for every $\theta\in\R$.
    \end{proof}  }

    {We record the following properties of the limit cycle for later use. For its hyperbolicity, see~\cite[Theorem~A]{CGP-1997-CJM}, \cite[Theorem~2]{GYZ-2015-JDE}, \cite[Theorem~2.1(6)]{CV-2021-EJQTDE} and \cite[Theorem~4.1(vi)]{ACL-2026-MC}. The formula for the nontrivial Floquet multiplier also follows from~\cite[Lemma~11(ii)]{CGP-1997-CJM}.}

    {\begin{proposition}\label{dynamics}
    Suppose that $n$ is odd and $g$ is nowhere zero. If $\lambda\sigma I<0$, then system~\eqref{sys} has a unique limit cycle, and the corresponding solution $\rho_*$ of~\eqref{rho} is positive and $\pi$-periodic. The least period $T_*$ and the nontrivial Floquet multiplier $\mu$ of the limit cycle are given by
    \begin{equation}\label{multiplier}
    T_*=-\frac{\sigma I}{\lambda},\qquad
    \mu=\exp\bigl((1-n)\lambda T_*\bigr).
    \end{equation}
    Consequently, the limit cycle is hyperbolic, stable for $\lambda>0$ and unstable for $\lambda<0$.
    \end{proposition}  }

    {\begin{proof}
    By Lemma~\ref{angle}, system~\eqref{sys} has a unique closed orbit corresponding to a positive $2\pi$-periodic solution $\rho_*$ of~\eqref{rho}. Since $n$ is odd, the coefficients of~\eqref{rho} are $\pi$-periodic. Hence $\rho_*(\theta+\pi)$ is also a $2\pi$-periodic solution, and Lemma~\ref{periodic} gives $\rho_*(\theta+\pi)=\rho_*(\theta)$.

    Since $\dot\theta=g(\theta)\rho_*(\theta)$ on the cycle, the integral identity in the proof of Lemma~\ref{angle} yields
    \[
    T_*=\int_0^{2\pi} \frac{d\theta}{|g(\theta)|\rho_*(\theta)}
    =-\frac{\sigma I}{\lambda}.
    \]
    Over one least period, the polar angle changes by $2\pi\sigma$. Taking $\rho$ as a transverse coordinate and integrating the variational equation of~\eqref{rho} in the direction of the flow, we obtain
    \[
    \mu=\exp\left((n-1)\int_0^{2\pi\sigma}
    \frac{f(\theta)}{g(\theta)}\,d\theta\right)
    =\exp\bigl((1-n)\lambda T_*\bigr).
    \]
    Since $n>1$ and $T_*>0$, we have $0<\mu<1$ for $\lambda>0$ and $\mu>1$ for $\lambda<0$.
    \end{proof}  }

	\section{Proof of Theorem~\ref{general} and its applications}\label{sec-first}

    {We begin with two auxiliary lemmas for the proof of Theorem~\ref{general}. Although the first follows from~\cite[Theorem~2.1]{MON-2008-JPAA}, we include a short proof for completeness. Given an algebraic solution of a first-order linear differential equation, we use its minimal polynomial to construct a rational solution of the same equation. Bruns~\cite{B-1887-AM} used a similar argument in the study of algebraic first integrals, see also~\cite[Proposition~5.2(a)]{Z-2017-DM}.}
	
	\begin{lemma}\label{minimal}
    Let $\alpha(s),\beta(s)\in\mathbb{R}(s)$, where $\mathbb{R}(s)$ denotes the field of rational functions. Consider the equation
    \[
    w'=\alpha(s)w+\beta(s),
    \]
    where $w=w(s)$ is the unknown function. If this equation has a real algebraic solution, then it has a real rational solution.
	\end{lemma}

	\begin{proof}
    Suppose that the equation has a real analytic algebraic solution $w=w(s)$. Let
    \[
    M(s,Z)=Z^l+c_{l-1}(s)Z^{l-1}+\cdots+c_0(s)\in\R(s)[Z]
    \]
    be the monic minimal polynomial of $w$ over $\R(s)$. Differentiating $M(s,w(s))=0$ and substituting the differential equation, we obtain
    \[
    \left[M_s+(\alpha Z+\beta)M_Z\right] \big|_{Z=w(s)}=0.
    \]
    By the definition of the minimal polynomial, we have
    \[
    M \bigm| \left[M_s+(\alpha Z+\beta)M_Z\right].
    \]
    The latter has degree at most $l$ in $Z$, and its coefficient of $Z^l$ is $l\alpha$. Consequently,
    \[
    M_s+(\alpha Z+\beta)M_Z=l\alpha M.
    \]
    Comparison of the coefficients of $Z^{l-1}$ gives
    \[
    c_{l-1}'(s)=\alpha c_{l-1}(s)-l\beta.
    \]
    Set $R(s)=-c_{l-1}(s)/l\in\R(s)$. Then $R(s)$ satisfies $R'=\alpha R+\beta$.
	\end{proof}

    {The slope coordinate $s=\tan\theta$ is undefined when $\cos\theta=0$. The following lemma shows that the angular solution obtained from a real rational solution of~\eqref{rational} extends analytically to the whole real axis and is $\pi$-periodic.}
    
    \begin{lemma}\label{extension}
    {Suppose that $n$ is odd and $g$ is nowhere zero. Let $R(s)$ be a real rational solution of~\eqref{rational}. Then the function
    \[
    \widehat\rho(\theta)
    =\frac{R(\tan\theta)}{\cos^{n-1}\theta}
    \]
    extends uniquely to a real analytic $\pi$-periodic solution of~\eqref{rho} on $\R$. Moreover, $R$ is the unique solution of~\eqref{rational} in $\R(s)$, has neither zeros nor poles on $\R$, and satisfies
    \begin{equation}\label{asymptotic}
    \lim_{s\to\pm\infty}s^{n-1}R(s)
    =\widehat\rho(\pi/2)\neq0.
    \end{equation}
    If system~\eqref{sys} also admits a limit cycle with polar equation $r=r_*(\theta)$, then
    \[
    \widehat\rho(\theta)=\rho_*(\theta)=r_*^{n-1}(\theta)>0,
    \]
    where $\rho_*$ is the positive $\pi$-periodic solution of~\eqref{rho} given in Proposition~$\ref{dynamics}$.}
    \end{lemma}

    \begin{proof}
 {On any interval where $\cos\theta\neq0$ and $R(\tan\theta)$ is finite, the change of variables $s=\tan\theta$ and $z=\rho\cos^{n-1}\theta$ transforms~\eqref{rational} into~\eqref{rho}. Thus $\widehat\rho$ satisfies~\eqref{rho} wherever it is defined. Since $R$ is rational, $\widehat\rho$ is meromorphic in a neighborhood of the real axis.}

    We first show that $\widehat\rho$ has no real poles. Suppose, to the contrary, that $\widehat\rho$ has a pole of order $j\geq1$ at some $\theta_0\in\R$. Then
    \[
    \widehat\rho(\theta)
    =\frac{a_{-j}}{(\theta-\theta_0)^j}
    +O\bigl((\theta-\theta_0)^{-j+1}\bigr),
    \qquad a_{-j}\neq0.
    \]
    Differentiating gives
    \[
    \widehat\rho'(\theta)
    =-\frac{ja_{-j}}{(\theta-\theta_0)^{j+1}}
    +O\bigl((\theta-\theta_0)^{-j}\bigr).
    \]
    Thus $\widehat\rho'$ has a pole of order $j+1$ at $\theta_0$. On the other hand, equation~\eqref{rho} can be written as
    \[
    \widehat\rho'=A(\theta)\widehat\rho+B(\theta),
    \]
    where
    \[
    A(\theta)=\frac{(n-1)f(\theta)}{g(\theta)},
    \qquad
    B(\theta)=\frac{(n-1)\lambda}{g(\theta)}.
    \]
    Since $g$ is nowhere zero, both $A$ and $B$ are analytic near $\theta_0$. Hence the right-hand side is either analytic at $\theta_0$ or has a pole of order at most $j$ there, a contradiction.

    Consequently,  all real singularities of  $\widehat\rho$ are removable, and so  $\widehat\rho$ can be extended analytically to the whole real axis and still satisfies \eqref{rho}. The $\pi$-periodicity of $\widehat\rho$ follows easily from the facts that $n-1$ is even, and
    \[
    \tan(\theta+\pi)=\tan\theta, \qquad
    \cos^{n-1}(\theta+\pi)=\cos^{n-1}\theta.
    \]

    {By Lemma~\ref{periodic} with $L=2\pi$, $\widehat\rho$ is the unique real $2\pi$-periodic solution of~\eqref{rho} and has no zeros. From the identity
    \(R(\tan\theta)
    =\widehat\rho(\theta)\cos^{n-1}\theta,\)
    taking $\theta=\arctan s$, we obtain
    \[
    R(s)=\frac{\widehat\rho(\arctan s)}
    {(1+s^2)^{(n-1)/2}}.
    \]
    The right-hand side is real analytic and nowhere zero on $\R$. Hence $R$ has neither real zeros nor real poles and has the same sign as $\widehat\rho$. This formula also determines $R$ uniquely, since $\widehat\rho$ is unique.}

    {To prove~\eqref{asymptotic}, set $s=\tan\theta$. Then
    \[
    s^{n-1}R(s)
    =\tan^{n-1}\theta\,R(\tan\theta)
    =\sin^{n-1}\theta\,\widehat\rho(\theta).
    \]
    As $s\to\pm\infty$, we have $\theta=\arctan s\to\pm\pi/2$. Since $n-1$ is even and $\widehat\rho$ is continuous, $\pi$-periodic and nowhere zero, it follows that
    \[
    \lim_{s\to\pm\infty}s^{n-1}R(s)
    =\lim_{\theta\to\pm\pi/2}
    \sin^{n-1}\theta\,\widehat\rho(\theta)
    =\widehat\rho(\pi/2)\neq0.
    \]

    Finally, suppose that system~\eqref{sys} admits a limit cycle with polar equation $r=r_*(\theta)$. By Proposition~\ref{dynamics}, the function $\rho_*(\theta)=r_*^{n-1}(\theta)$ is a positive $\pi$-periodic solution of~\eqref{rho}. The uniqueness established above gives
    \[
    \widehat\rho(\theta)=\rho_*(\theta)=r_*^{n-1}(\theta)>0.
    \]  }
    \end{proof}
	
	\begin{proof}[\bf Proof of Theorem~\ref{general}]
		By Lemma~\ref{angle}, $n$ is odd and $g$ is nowhere zero. Let $\gamma$ be the limit cycle mentioned in the theorem.
		
\noindent		\emph{$(i)$ implies $(ii)$.}
        Let $\Psi\in\mathbb R[x,y]$ be a nonzero polynomial that vanishes on $\gamma$. Choose a solution $(x(t),y(t))$ parametrizing any compact arc of $\gamma$ in the half-plane $x>0$. We use the slope $s=y/x$ as a local parameter and denote the corresponding coordinate functions by $x_*(s)$ and $y_*(s)$. Indeed, Lemma~\ref{reduction} gives $h(s)\ne0$, and hence
        \[
        \dot s=x^{n-1}h(s)\ne0
        \]
        along the orbit arc. Since $x(t)$ and $y(t)$ are real analytic and $x(t)>0$, the function $s(t)$ is real analytic. The analytic inverse function theorem therefore gives a local real analytic inverse function $t=t(s)$. Consequently,
        \[
        x_*(s)=x(t(s)),\qquad y_*(s)=sx_*(s)
        \]
        are real analytic functions satisfying
        \[
        \Psi(x_*(s),sx_*(s))=0.
        \]
        To show that $x_*$ is algebraic over $\mathbb R(s)$, we first verify that the polynomial
        \[
        \widetilde\Psi(X,s)=\Psi(X,sX)
        \]
        is not identically zero. Let $d=\deg\Psi$ and $\Psi_k$ denote the homogeneous term of degree $k$ of $\Psi$. By homogeneity,
        \[
        \widetilde\Psi(X,s)
        =\Psi(X,sX)
        =\sum_{k=0}^{d}\Psi_k(1,s) X^k.
        \]
        Since $\Psi\not\equiv0$, at least one coefficient $\Psi_k(1,s)$ is not identically zero. Thus $\widetilde\Psi$ is a nonzero polynomial in $\mathbb R(s)[X]$, and the identity
        \[
        \widetilde\Psi(x_*(s),s)=0
        \]
        shows that $x_*$ is algebraic over $\mathbb R(s)$, and hence so is $z_*=x_*^{n-1}$.

        By \eqref{slope}, $z_*$ also satisfies
        \[
        z_*'=\frac{(n-1)p(s)}{h(s)}z_*+\frac{(n-1)\lambda}{h(s)}.
        \]
        Since $z_*$ is algebraic over $\R(s)$ and both coefficients belong to $\R(s)$, Lemma~\ref{minimal} implies that equation~\eqref{rational} admits a real rational solution $R(s)$. 
        {By Lemma~\ref{extension}, the angular solution $\widehat\rho$ associated with $R$ coincides with $\rho_*$ on $\R$. Thus, for every $(x,y)\in\gamma$ with $x\neq0$, we have
        \[
        R(y/x)=\rho_*(\theta)\cos^{n-1}\theta=x^{n-1}.
        \]
        In particular, $R(s)=z_*(s)$ on the arc chosen above. }
		
\noindent		\emph{$(ii)$ implies $(iii)$.}
        Write $R(s)=A(s)/B(s)$ with coprime polynomials $A,B\in\mathbb R[s]$. By Lemma~\ref{extension},
        \[
        R(\tan\theta)=\cos^{n-1}\theta\,\rho_*(\theta)>0
        \]
        whenever $\cos\theta\neq0$. Since $\rho_*$ is real analytic and positive, $R$ has neither real zeros nor real poles. Thus $A$ and $B$ have no real zeros and have the same sign on $\mathbb R$. By changing both signs if necessary, we may assume
        $
        A(s)>0$, $B(s)>0$, $s\in\mathbb R.
        $ 
        Moreover, \eqref{asymptotic} gives
        \[
        \lim_{s\to\pm\infty}s^{n-1}\frac{A(s)}{B(s)}
        =\widehat\rho(\pi/2)\neq0.
        \]
        This limit forces
        \[
        \deg B-\deg A=n-1.
        \]
        Since both polynomials are strictly positive on $\mathbb R$, they have even degrees and positive leading coefficients. We can therefore write
        \[
        \deg A=2k,\qquad \deg B=2k+n-1,
        \]
        where $k\geq0$ is an integer.

        Using the degrees just determined, we homogenize $A$ and $B$ by setting
        \begin{align*}
        A_{2k}(x,y)=x^{2k}A\left(\frac{y}{x}\right), \qquad
        B_{2k+n-1}(x,y)=x^{2k+n-1}B\left(\frac{y}{x}\right).
        \end{align*}
        These expressions extend to homogeneous polynomials on $\mathbb R^2$ satisfying
        \[
        A_{2k}(x,y)>0,\qquad B_{2k+n-1}(x,y)>0
        \]
        for all $(x,y)\neq(0,0)$. In fact, for $x\neq0$, positivity follows from $A,B>0$ and their even degrees; when $x=0$ and $y\neq0$, their values are the corresponding positive leading coefficients multiplied by even powers of $y$. Since homogenization to the exact degrees introduces no factor $x$, the coprimality of $A$ and $B$ implies that $A_{2k}$ and $B_{2k+n-1}$ are also coprime.

        With these homogenizations, set
        \[
        V(x,y)=\frac{A_{2k}(x,y)}{B_{2k+n-1}(x,y)}
        =x^{1-n}R(s),
        \qquad s=\frac{y}{x}.
        \]
        For $x\neq0$, differentiation gives
        \begin{align*}
        V_x=x^{-n}((1-n)R-sR'), \qquad
        V_y=x^{-n}R'.
        \end{align*}
        Using $h(s)=q(s)-sp(s)$ and
        \[
        R'=\frac{(n-1)p}{h}R+\frac{(n-1)\lambda}{h},
        \]
        we obtain
        \[
        \mathcal{Y}V=(n-1)\lambda.
        \]
        This is equivalent to
        \[
        B_{2k+n-1}\mathcal{Y}A_{2k}
        -A_{2k}\mathcal{Y}B_{2k+n-1}
        =(n-1)\lambda B_{2k+n-1}^2,
        \]
        which proves \eqref{positive}.

        Finally, define
        \[
        \Phi(x,y)=B_{2k+n-1}(x,y)-A_{2k}(x,y).
        \]
        For $x\neq0$,
        \[
        \Phi(x,y)=x^{2k}\bigl(x^{n-1}B(s)-A(s)\bigr).
        \]
        At each point of $\gamma$ with $x\neq0$, we have $x^{n-1}=R(s)=A(s)/B(s)$, so the factorization above gives $\Phi(x,y)=0$. Since these points are dense in $\gamma$ and $\Phi$ is continuous, $\Phi$ vanishes on the entire limit cycle. Conversely, let $(x,y)\neq(0,0)$ satisfy $\Phi(x,y)=0$ and write $x=r\cos\theta$, $y=r\sin\theta$, with $r>0$. By homogeneity,
        \[
        r^{n-1}
        =\frac{A_{2k}(\cos\theta,\sin\theta)}
        {B_{2k+n-1}(\cos\theta,\sin\theta)}.
        \]
        When $\cos\theta\neq0$, this gives
        \[
        r^{n-1}
        =\frac{R(\tan\theta)}{\cos^{n-1}\theta}
        =\rho_*(\theta).
        \]
        The positive definiteness of the homogeneous polynomials makes the ratio continuous for all $\theta$, so this equality also holds when $\cos\theta=0$. Thus every nonzero real zero of $\Phi$ satisfies the polar equation of $\gamma$, and therefore
        \[
        \gamma=
      \left  \{(x,y)\in\mathbb R^2:
        \Phi(x,y)=0\right\}
        \setminus\{(0,0)\}.
        \]
		
\noindent		\emph{$(iii)$ implies $(i)$.}
        Since $B_{2k+n-1}>0$ on $\mathbb R^2\setminus\{(0,0)\}$, the quotient $V=A_{2k}/B_{2k+n-1}$ is real analytic there. The quotient rule and \eqref{positive} give $\Y V=(n-1)\lambda$. Since $V$ is homogeneous of degree $1-n$, Euler's identity gives $\E V=(1-n)V$, where $\E=x\partial_x+y\partial_y$. Hence
        \begin{equation}\label{transverse}
            \X V=\lambda\E V+\Y V=(n-1)\lambda(1-V).
        \end{equation}
        For any solution with \((x(0),y(0))\neq(0,0)\), we have \(V(x(t),y(t))-1=Ce^{(1-n)\lambda t}\). Thus the level set $\Gamma=\{V=1\}$ is invariant. Since $(n-1)\lambda\neq0$, periodicity forces $C=0$, so every periodic orbit lies in $\Gamma$.

        By homogeneity, $\Gamma$ has the polar equation
        \[
        r=r(\theta)=\left( \frac{A_{2k}(\cos\theta,\sin\theta)}{B_{2k+n-1}(\cos\theta,\sin\theta)} \right)^{1/(n-1)}.
        \]
        Both polynomials are positive on the unit circle, so $r(\theta)$ is smooth, strictly positive, and $2\pi$-periodic. Since $\dot\theta=g(\theta)r(\theta)^{n-1}\neq0$ on this invariant simple closed curve, each solution on $\Gamma$ returns to its initial point in finite time. Thus $\Gamma$ is the unique periodic orbit and coincides with the given limit cycle $\gamma$.

        Away from the origin, \(\Gamma\) is precisely the zero set of \(\Phi=B_{2k+n-1}-A_{2k}\). The two polynomials have different degrees, so $\Phi\not\equiv0$ and $\gamma$ is algebraic. The real rational solution of~\eqref{rational} is unique by Lemma~\ref{extension}. Conversely, by~\eqref{positive} and homogeneity, any pair of polynomials in (iii) yields a reduced rational solution
        \[
        R(s)=\frac{A_{2k}(1,s)}{B_{2k+n-1}(1,s)}
        \]
        of~\eqref{rational}. The uniqueness of $R$ and the positive definiteness of both polynomials imply that the pair is unique up to a common positive constant factor.
	\end{proof}

    The next proposition gives the action of $\Y$ on the two homogeneous polynomials in~\eqref{positive} and the cofactor of their difference $\Phi$ with respect to $\X$.
	
	\begin{proposition}
    Under the condition \textup{(iii)} of Theorem~$\ref{general}$, there is a homogeneous polynomial $K_{n-1}$ of degree $n-1$ such that
    \begin{equation}\label{cofactor-identities}
    \Y B_{2k+n-1}=K_{n-1}B_{2k+n-1},\qquad
    \Y A_{2k}=K_{n-1}A_{2k}+(n-1)\lambda B_{2k+n-1}.
    \end{equation}
	Consequently,
	\[
	\X(B_{2k+n-1}-A_{2k})=(2k\lambda+K_{n-1})(B_{2k+n-1}-A_{2k}).
	\]
	\end{proposition}

	\begin{proof}
    Equation \eqref{positive} can be written as
    \begin{equation}\label{preceding identity}
        B_{2k+n-1}\bigl(\mathcal{Y}A_{2k}-(n-1)\lambda B_{2k+n-1}\bigr)=A_{2k}\mathcal{Y}B_{2k+n-1}.
    \end{equation}
    Since $A_{2k}$ and $B_{2k+n-1}$ are coprime, it follows that $B_{2k+n-1}$ divides $\mathcal{Y}B_{2k+n-1}$. Define
    \[
    K_{n-1}:=\frac{\mathcal{Y}B_{2k+n-1}}{B_{2k+n-1}}\in\mathbb R[x,y].
    \]
    For simplicity, write $A=A_{2k}$ and $B=B_{2k+n-1}$. Suppose, to the contrary, that $\Y B\equiv0$. Then~\eqref{positive} gives
    \[
    \Y A=(n-1)\lambda B.
    \]
    Since $B$ is positive definite and homogeneous of positive degree, the level set $B=1$ is nonempty and compact. Moreover, Euler's identity
    \[
    \E B=(2k+n-1)B
    \]
    shows that this level set is regular. Since $\Y B\equiv0$, the vector field $\Y$ is tangent to it. At a point where $A$ attains its maximum on $B=1$, we therefore have $\Y A=0$, contradicting $\Y A=(n-1)\lambda\ne0$. This implies that $\Y B\not\equiv0$.

    {Comparing the homogeneous degrees on both sides of the first identity in~\eqref{cofactor-identities} shows that $K_{n-1}$ is homogeneous of degree $n-1$.}
    Substituting $\mathcal{Y}B_{2k+n-1}=K_{n-1}B_{2k+n-1}$ into equation \eqref{preceding identity} gives
    \[
    \mathcal{Y}A_{2k}=K_{n-1}A_{2k}+(n-1)\lambda B_{2k+n-1}.
    \]
    Using $\mathcal{X}=\lambda\mathcal{E}+\mathcal{Y}$ and Euler's identity, we obtain
    \[
	\X(B_{2k+n-1}-A_{2k})=(2k\lambda+K_{n-1})(B_{2k+n-1}-A_{2k}),
	\]
    that is, the cofactor of \(B_{2k+n-1}-A_{2k}\) is \(2k\lambda+K_{n-1}\).
	\end{proof}

    \begin{remark}
    On $\gamma$, we have $B_{2k+n-1}=A_{2k}$. Euler's identity gives
    \[
    \mathcal{E}\Phi=(n-1)A_{2k}>0.
    \]
    Thus, $\nabla\Phi\ne0$ on $\gamma$, so $\gamma$ lies in the nonsingular part of the algebraic curve $\Phi=0$. When $k>0$, the origin is also a zero of $\Phi$, but it does not belong to $\gamma$. The polynomial $\Phi$ need not be irreducible. The next proposition determines the irreducible factor containing $\gamma$ and shows that $\Phi$ can be reducible only when $k=0$.
    \end{remark}

    \begin{proposition}\label{prop:alc-degree}
    Let $\gamma$ be an algebraic limit cycle of system~\eqref{sys} and let $R(s)=A(s)/B(s)$ be the reduced rational solution in Theorem~\textup{\ref{general}}, with $A,B>0$ on $\R$. Let $\delta$ be the greatest common divisor of the multiplicities of all finite complex zeros and poles of $R$. The following statements hold.
    \begin{itemize}
    \item[$(a)$] $A=C^\delta$ and $B=D^\delta$, where $C,D\in\R[s]$ are positive on $\R$.

    \item[$(b)$] {Let $C^h(x,y)$ and $D^h(x,y)$ denote the homogenizations of $C$ and $D$, respectively.} Then $D^h-C^h$ is irreducible in $\C[x,y]$ and defines the invariant algebraic curve containing $\gamma$.

    \item[$(c)$] In particular,
    \[
    \deg\gamma=\frac{\deg B}{\delta}.
    \]
    If $\deg A=2k>0$, then $\delta=1$ and $\deg\gamma=n-1+2k$. If $A$ is constant, then $\deg\gamma$ is a positive even divisor of $n-1$.
    \end{itemize}
    \end{proposition}

    \begin{proof}
    \noindent $(a)$ Since $\deg B-\deg A=n-1>0$, $R$ has at least one finite pole, so $\delta$ is well defined. By the definition of $\delta$ and the coprimality of $A$ and $B$, the multiplicity of every zero of either polynomial is divisible by $\delta$. Since $A$ and $B$ have real coefficients and are strictly positive on $\R$, their zeros occur in complex conjugate pairs.

    {For $P=A$ or $B$, let $a>0$ be its leading coefficient and let $\zeta_1,\ldots,\zeta_r$ be its distinct zeros in the upper half-plane, with respective multiplicities $\delta m_1,\ldots,\delta m_r$. Pairing conjugate linear factors gives
    \begin{align*}
    P(s)
    =a\prod_{i=1}^r \bigl[(s-\zeta_i)(s-\overline{\zeta_i})\bigr]^{\delta m_i}
    =\left\{ a^{1/\delta}\prod_{i=1}^r \bigl[(s-\operatorname{Re}\zeta_i)^2 +(\operatorname{Im}\zeta_i)^2\bigr]^{m_i}
    \right\}^{\delta}.
    \end{align*}
    Since each quadratic factor is strictly positive on $\R$, we obtain $A=C^\delta$ and $B=D^\delta$, where $C,D\in\R[s]$ are coprime and strictly positive on $\R$.  }

    \medskip
    \noindent $(b)$ 
    {For $x\neq0$, the homogenizations are given by
    \[
    C^h(x,y)=x^{\deg C}C(y/x),\qquad D^h(x,y)=x^{\deg D}D(y/x).
    \]
    Since $C$ and $D$ are positive on $\R$, they have even degrees and positive leading coefficients. Hence $C^h$ and $D^h$ are positive on $\R^2\setminus\{(0,0)\}$. By Theorem~\ref{general}, $\gamma$ consists of the nonzero real points of $(D^h)^\delta=(C^h)^\delta$, or equivalently, of $D^h-C^h=0$. }

    {Although $D^h-C^h$ has real coefficients, we shall prove the stronger assertion that it is irreducible in $\C[x,y]$.} Set
    \[
    j=\deg D-\deg C=\frac{n-1}{\delta}.
    \]
    Treating $s$ as an indeterminate, we substitute $y=sx$ into $D^h(x,y)-C^h(x,y)$ and obtain
    \[
    D^h(x,sx)-C^h(x,sx)
    =x^{\deg C}\bigl(D(s)x^j-C(s)\bigr)
    \quad\text{in }\C[s,x].
    \]

    We first prove that $D(s)x^j-C(s)$ is irreducible in $\C[s,x]$. Since $C$ and $D$ are coprime, Gauss's lemma~\cite{DF-2004} reduces the problem to proving that $x^j-C(s)/D(s)$ is irreducible in $\C(s)[x]$.

    {Suppose that $x^j-C(s)/D(s)$ has a monic factor
    \[
    H(x)=x^t+\sum_{r=0}^{t-1}a_r(s)x^r
    \in\C(s)[x],\qquad 0<t<j.
    \]
    Let $z_1,\ldots,z_t$ be the zeroes of $H$ in an algebraic closure of $\C(s)$. Since $H$ divides $x^j-C(s)/D(s)$, each $z_i$ satisfies $z_i^j=C(s)/D(s)$. Comparing constant terms in $H(x)=\prod_{i=1}^t(x-z_i)$ gives
    \[
    a(s):=\prod_{i=1}^t z_i=(-1)^t a_0(s)\in \C(s).
    \]
    It follows that
    \[
    a(s)^j=\prod_{i=1}^t z_i^j
    =\left(\frac{C(s)}{D(s)}\right)^t.
    \] }
    Taking orders at each finite zero or pole $\alpha$ of $C/D$ gives
    \[
    j\,\ord_\alpha a=t\,\ord_\alpha(C/D).
    \]
    By the definition of $\delta$, the multiplicities of the finite zeros and poles of $C/D$ have no common divisor greater than one. Hence $j\mid t$, contradicting $0<t<j$.

    Now suppose that
    \[
    D^h(x,y)-C^h(x,y)=L(x,y)M(x,y)
    \quad\text{in }\C[x,y].
    \]
    {Substituting $y=sx$ gives
    \[
    L(x,sx)M(x,sx)
    =x^{\deg C}\bigl(D(s)x^j-C(s)\bigr).
    \]
    Since $\C[s,x]$ is a unique factorization domain, the irreducible polynomial $D(s)x^j-C(s)$ divides either $L(x,sx)$ or $M(x,sx)$. Without loss of generality, we may assume that it divides $L(x,sx)$. Since $\deg C<\deg D$, we have
    \[
    \deg_s\bigl(D(s)x^j-C(s)\bigr)=\deg D.
    \]
    Since each monomial $x^a y^b$ becomes $s^b x^{a+b}$ under the substitution $y=sx$, we have $\deg_s L(x,sx)\leq\deg L$. Consequently,
    \[
    \deg L\geq\deg_s L(x,sx)
    \geq\deg D=\deg(D^h-C^h).
    \] }
    Thus $M$ is a constant, proving that $D^h-C^h$ is irreducible in $\C[x,y]$. Since it vanishes on $\gamma$, it defines the unique irreducible invariant algebraic curve containing $\gamma$.

    \medskip
    \noindent $(c)$ By part~$(b)$,
    \[
    \deg\gamma=\deg(D^h-C^h)=\deg D=\frac{\deg B}{\delta}.
    \]
    Suppose that $\deg A=2k>0$ and let $\zeta$ be any zero of $A$. Since $A$ and $B$ are coprime, $B(\zeta)\neq0$. Substituting $R=A/B$ into~\eqref{rational}, clearing denominators and setting $s=\zeta$ yields
    \[
    h(\zeta)A'(\zeta)=(n-1)\lambda B(\zeta)\neq0.
    \]
    Thus every zero of $A$ is simple, so $\delta=1$ and $\deg\gamma=n-1+2k$. If $A$ is a constant, then $\deg\gamma=\deg D=(n-1)/\delta$. Since $D$ is strictly positive on $\R$, its degree is even. Hence $\deg\gamma$ is a positive even divisor of $n-1$.
    \end{proof}

    \begin{remark}
    It follows from Proposition~\textup{\ref{prop:alc-degree}} that $\Phi=B_{2k+n-1}-A_{2k}$ is reducible in $\C[x,y]$ if and only if $k=0$ and $\delta>1$. Indeed, in this case, $D^h-C^h$ is a proper factor of $\Phi=(D^h)^\delta-(C^h)^\delta$.
    \end{remark}

    We now remove the assumption in Theorem~\ref{general} that a limit cycle exists.
	
    \begin{corollary}\label{no-prior}
    Suppose that $n$ is odd and $g$ is nowhere zero. Then the following statements are equivalent.
    \begin{enumerate}
    \item [(i)] System~\eqref{sys} has an algebraic limit cycle.
    \item [(ii)] $\lambda\sigma I<0$ and equation~\eqref{rational} has a real rational solution.
    \item [(iii)] Equation~\eqref{rational} has a real rational solution $R(s)$ with $R(0)>0$.
    \item [(iv)] For some integer $k\geq0$, there exist coprime positive definite homogeneous polynomials $A_{2k}$ and $B_{2k+n-1}$ satisfying~\eqref{positive}.
    \end{enumerate}
    \end{corollary}

\begin{proof}
By Lemma~\ref{angle}, system~\eqref{sys} admits a limit cycle if and only if $\lambda\sigma I<0$. Theorem~\ref{general} then shows that (i) and (ii) are equivalent and that (i) implies (iv). Conversely, suppose that (iv) holds. The argument based on~\eqref{transverse} in the proof of Theorem~\ref{general} shows that the nonzero real points of $B_{2k+n-1}-A_{2k}=0$ form the unique periodic orbit of system~\eqref{sys}. Hence (i) holds.

Once the equivalence between (ii) and (iii) is proved, we are done. Let $R(s)$ be a real rational solution of equation \eqref{rational}. By Lemma~\ref{extension}, the associated periodic angular solution $\widehat\rho$ has no zeros and satisfies $\widehat\rho(0)=R(0)$. If $\lambda\sigma I<0$, then $\widehat\rho=\rho_*>0$, so $R(0)>0$. Conversely, if $R(0)>0$, then $\widehat\rho>0$ everywhere, and $r^{n-1}=\widehat\rho(\theta)$ defines a periodic orbit. Lemma~\ref{angle} then gives $\lambda\sigma I<0$.
\end{proof}

    Throughout the remainder of this section, we assume that $n$ is odd and $g$ is nowhere zero. By Lemma~\ref{reduction}, $h$ has degree $n+1$ and no real zeros.

    To apply Theorem~\ref{general} and Corollary~\ref{no-prior}, we need to determine whether equation~\eqref{rational} admits a real rational solution and, if so, how to compute it. We first construct a polynomial $D(s)$ divisible by the reduced denominator of every such solution. Here and in the remainder of this section, $D$ denotes this common denominator and should not be confused with the polynomial $D$ in Proposition~\ref{prop:alc-degree}. We can then write $R(s)=N(s)/D(s)$, where $N(s)$ is a polynomial whose degree is bounded by the asymptotic formula~\eqref{asymptotic}. Substituting this expression into~\eqref{rational} and comparing its coefficients yields a finite linear system for the coefficients of $N(s)$.

    To construct $D(s)$, we first locate the possible poles of $R(s)$ and bound their orders. The following lemma shows that every finite pole of $R(s)$ is a complex zero $\alpha$ of $h(s)$ and that its order can be bounded using the local expansions of $h(s)$ and $p(s)$ at $\alpha$.

\begin{lemma}\label{polebound}
    Suppose that a rational solution $R(s)$ of \eqref{rational} has a finite pole of order $j$ at $\alpha$. Then $\alpha$ is a zero of $h(s)$. Let $\nu$ be the multiplicity of this zero. If $j>\nu-1$, the first nonzero term in the Taylor expansion of $p$ at $\alpha$ is $p_{\alpha,\nu-1}(s-\alpha)^{\nu-1}$, and
    \begin{equation}\label{expression of j}
    j=(1-n)\frac{p_{\alpha,\nu-1}}{h_{\alpha,\nu}}\in\Z_+,
    \end{equation}
    where $h_{\alpha,\nu}$ is the coefficient of $(s-\alpha)^\nu$ in the Taylor expansion of $h$ at $\alpha$.
\end{lemma}

	\begin{proof}
    Let $\alpha$ be a finite pole of $R$ of order $j\ge1$. By \eqref{rational},
    \[
    hR'=(n-1)(pR+\lambda).
    \]
    Since $p$ is a polynomial, the right-hand side has at most a pole of order $j$ at $\alpha$. If $h(\alpha)\neq0$, the left-hand side would have a pole of order $j+1$ at $\alpha$, contradicting~\eqref{rational}. Hence $h(\alpha)=0$.

    We next consider the case $j>\nu-1$, where $\nu$ is the multiplicity of $\alpha$ as a zero of $h$. Near $\alpha$, write
    \[
    h(s)=h_{\alpha,\nu}(s-\alpha)^\nu+O\Bigl((s-\alpha)^{\nu+1}\Bigr),\qquad
    R(s)=c(s-\alpha)^{-j}+O\Bigl((s-\alpha)^{1-j}\Bigr),
    \]
    where $h_{\alpha,\nu}\ne0$ and $c\ne0$. Then $hR'$ has the leading term $-jc\,h_{\alpha,\nu}(s-\alpha)^{\nu-j-1}$. Since $\nu-j-1<0$ and $hR'-(n-1)pR$ is constant by \eqref{rational}, $(n-1)pR$ must have the same leading term. In particular, $p\not\equiv0$. Let $p_{\alpha,u}(s-\alpha)^u$ be the first nonzero term in the Taylor expansion of $p$ at $\alpha$. The leading exponent of $pR$ is then $u-j$, so $u-j=\nu-j-1$ and hence $u=\nu-1$.

    Comparing the coefficients of $(s-\alpha)^{\nu-j-1}$ in \eqref{rational} now gives $-jc\,h_{\alpha,\nu}=(n-1)c\,p_{\alpha,\nu-1}$. Since $c\ne0$, we obtain equation \eqref{expression of j}.
	\end{proof}

For each distinct complex zero $\alpha$ of $h$, let $\nu_\alpha=\ord_\alpha h$ denote its multiplicity. Let $p_{\alpha,k}$ denote the coefficient of $(s-\alpha)^k$ in the Taylor expansion of $p$ at $\alpha$ and set
\[
 j_\alpha=(1-n)
 \frac{p_{\alpha,\nu_\alpha-1}}{h_{\alpha,\nu_\alpha}},
 \qquad
 K_\alpha=
 \begin{cases}
 \max\{\nu_\alpha-1,j_\alpha\},&
 \text{if }\ord_\alpha p=\nu_\alpha-1
 \text{ and }j_\alpha\in\Z_{+},\\
 \nu_\alpha-1,&\text{otherwise}.
 \end{cases}
\]
Here, we use the convention $\operatorname{ord}_\alpha 0=+\infty$. By Lemma~\ref{polebound}, any pole at $\alpha$ of a rational solution $R$ of \eqref{rational} has order at most $K_\alpha$. Define
\begin{equation}\label{eq:universal-D}
 D(s)=\prod_{h(\alpha)=0}(s-\alpha)^{K_\alpha},
 \qquad d=\deg D,
\end{equation}
where the product runs over all distinct complex zeros of $h$. Factors with $K_\alpha=0$ are omitted, and the empty product is taken to be one. Since $p$ and $h$ have real coefficients, $K_{\overline\alpha}=K_\alpha$. Thus $D$ is a monic real polynomial. The reduced denominator of every rational solution $R$ divides $D$. Thus we may write
\begin{equation}\label{eq:rational-ND}
 R(s)=\frac{N(s)}{D(s)},\qquad N\in\R[s],
\end{equation}
where $N$ and $D$ may have common factors. As the next theorem shows, the bound $\deg N\le d-(n-1)$ from \eqref{asymptotic} reduces the search for a real rational solution to a finite linear system for the coefficients of $N$.

\begin{theorem}\label{finite}
Suppose that $n$ is odd and $g$ is nowhere zero. If $d<n-1$, equation~\eqref{rational} has no real rational solution. If $d\ge n-1$, it has a real rational solution if and only if there exists a polynomial $N\in\mathbb R[s]$ of degree at most $d-(n-1)$ satisfying
\begin{equation}\label{finite-equation}
 hN'-\left((n-1)p+\frac{hD'}{D}\right)N=(n-1)\lambda D.
\end{equation}
Moreover, system~\eqref{sys} admits an algebraic limit cycle if and only if $d\geq n-1$ and there exists such a polynomial $N$ with $N(0)>0$. If system~\eqref{sys} has a limit cycle $\gamma$, then the sign condition $N(0)>0$ is automatic, and $\gamma$ is algebraic if and only if the resulting linear system for the coefficients of $N$ has a real solution.
\end{theorem}

\begin{proof}
Let $R$ be a real rational solution of \eqref{rational}. By Lemma~\ref{polebound} and the choice of $D$, the product $N=DR$ is a real polynomial. Moreover, \eqref{asymptotic} implies that \(\deg N=d-(n-1).\) Therefore, if $d<n-1$, equation \eqref{rational} has no real rational solution.

Now suppose that $d\geq n-1$. Since every zero of $D$ is also a zero of $h$, the expression
\[
 \frac{hD'}{D}=\sum_{h(\alpha)=0}K_\alpha\frac{h(s)}{s-\alpha}
\]
is a polynomial. Substituting $R=N/D$ into \eqref{rational} and multiplying by $D$ gives equation~\eqref{finite-equation}. Conversely, any real polynomial $N$ satisfying this identity gives a real rational solution $R=N/D$ of \eqref{rational}. Writing $N(s)=\sum_{k=0}^{d-(n-1)}c_k s^k$ and comparing coefficients in \eqref{finite-equation} yields a finite linear system for the $c_k$.

Finally, since $h$ has no real zeros by Lemma~\ref{reduction}, neither does $D$. As $D$ is monic, we have $D(s)>0$ on $\mathbb R$. Hence $N(0)>0$ if and only if $R(0)>0$. By Corollary~\ref{no-prior}, system~\eqref{sys} admits an algebraic limit cycle if and only if equation~\eqref{rational} has a real rational solution $R$ with $R(0)>0$. Under the substitution $R=N/D$, this is equivalent to the existence of a real polynomial solution $N$ of~\eqref{finite-equation} satisfying $\deg N\leq d-(n-1)$ and $N(0)>0$.

If system~\eqref{sys} has a limit cycle $\gamma$, then Lemma~\ref{extension} implies that every real rational solution $R$ of~\eqref{rational} satisfies $R(0)>0$. Thus the sign condition $N(0)>0$ is automatic. By Theorem~\ref{general}, $\gamma$ is algebraic if and only if \eqref{rational} has a real rational solution, or equivalently, if and only if the resulting linear system has a real solution.
\end{proof}

\begin{remark}
For $d\geq n-1$, write
\[
 N(s)=\sum_{j=0}^{r}c_js^j,\qquad r=d-(n-1).
\]
Let $p_n=[s^n]p$ and $h_{n+1}=[s^{n+1}]h=-p_n$. Since $D$ is monic of degree $d$, we have $[s^n](hD'/D)=dh_{n+1}$. Hence the coefficient of $s^{d+1}$ on the left-hand side of~\eqref{finite-equation} is
\[
 c_r\bigl[(r-d)h_{n+1}-(n-1)p_n\bigr]=0.
\]
Comparing the coefficients of $1,s,\ldots,s^d$ therefore yields a linear system of at most $d+1$ equations in $r+1$ unknowns.

 {For any solution of this linear system,~\eqref{asymptotic} gives $\deg N=d-(n-1)$. By Lemma~$\ref{extension}$, the angular solution $\widehat\rho$ corresponding to $R=N/D$ has no zeros. Since $\widehat\rho(0)=N(0)/D(0)$ and $D(0)>0$, we have $\widehat\rho>0$ if and only if $N(0)>0$. In this case, dividing $N$ and $D$ by their greatest common divisor gives $N/D=A/B$ with $\gcd(A,B)=1$. By Proposition~$\ref{prop:alc-degree}$, the degree of the limit cycle is $\deg B/\delta$, where $\delta$ is the greatest common divisor of the multiplicities of all complex zeros of $AB$.}

For systems with real algebraic coefficients, exact arithmetic allows us to compute $\nu_\alpha$ and $\ord_\alpha p$ at each complex zero $\alpha$ of $h$, determine whether $j_\alpha$ is a positive integer, and solve the linear system. Floating-point approximations alone cannot certify these results. For related algorithms based on universal denominators, see~$\cite{A-1989-UCMMP,B-1999-JSC}$.
\end{remark}

We now give a useful consequence.

\begin{corollary}
Suppose that $n$ is odd and $g$ is nowhere zero. Then the following statements hold.
\begin{enumerate}
\item[(i)] If all zeros of $h$ are simple and
\[
\frac{(1-n)p(\alpha)}{h'(\alpha)}
\notin\Z_+
\]
for every zero $\alpha$ of $h$, then
\eqref{rational} has no real rational solution. Consequently, if the system has a limit cycle, it must be nonalgebraic.

\item[(ii)] Let $\alpha$ be a zero of $h$
of multiplicity $\nu$, and suppose that $u=\operatorname{ord}_\alpha p<\nu-1.$ If a rational solution $R$ of \eqref{rational}
has a pole of order $j$ at $\alpha$, then
$j=u$. In particular, if $\nu\geq2$ and $p(\alpha)\ne0$,
then $R$ has no pole at $\alpha$.
\end{enumerate}
\end{corollary}

\begin{proof}
For (i), each zero $\alpha$ of $h$ is simple, so $\nu_\alpha=1$ and $j_\alpha=-(n-1)p(\alpha)/h'(\alpha)$. By hypothesis, $j_\alpha\notin\Z_{+}$, so $K_\alpha=\nu_\alpha-1=0$. Thus $D=1$ and $d=0<n-1$. Theorem~\ref{finite} then implies that \eqref{rational} has no real rational solution. By Theorem~\ref{general}, any limit cycle of system~\eqref{sys} is therefore nonalgebraic.

For (ii), suppose that $R$ has a pole of order $j$ at $\alpha$. The leading exponents of $pR$ and $hR'$ at $\alpha$ are $u-j$ and $\nu-j-1$, respectively. Since $u<\nu-1$, the leading term of $pR$ cannot be cancelled by $hR'$. Thus the lowest exponent on the left-hand side of
\[
hR'-(n-1)pR=(n-1)\lambda
\]
is $u-j$. The right-hand side is a nonzero constant, so $u-j=0$ and hence $j=u$. In particular, $R$ has no pole at $\alpha$ when $\nu\geq2$ and $p(\alpha)\ne0$, since in that case $u=0$.
\end{proof}

\section{Proof of Theorem~\ref{cubic}}\label{sec-second}

    We begin the proof of Theorem~\ref{cubic} by applying Theorem~\ref{general} to a cubic system with an algebraic limit cycle. The following lemma determines the degree of the numerator of the associated rational solution and shows that its reduced denominator is a power of an irreducible real quadratic polynomial. It also gives an equation for the algebraic curve containing the limit cycle. We use this description to derive the normal form.

\begin{lemma}\label{lem:cubic-denominator}
Suppose that system~\eqref{sys} with $n=3$ has an algebraic limit cycle $\gamma$, and set
\[
p(s)=P_3(1,s),\qquad q(s)=Q_3(1,s),\qquad h(s)=q(s)-sp(s).
\]
The next statements hold.
\begin{itemize}
\item The rational solution of~\eqref{rational} associated with $\gamma$ has the reduced form
\[
R(s)=\frac{A(s)}{H(s)^{k+1}},\qquad
H(s)=(s-\alpha)(s-\overline{\alpha}),
\]
where $\alpha\in\mathbb C\setminus\mathbb R$, $H\mid h$, and $k$ is a nonnegative integer with $\deg A=2k$. Both $A$ and $H$ are strictly positive on $\mathbb R$.

\item The homogenizations of $A$ and $H$,
\[
 A_{2k}(x,y)=x^{2k}A(y/x),\qquad
 H_2(x,y)=x^2H(y/x),
\]
are coprime and positive definite, and $H_2$ divides $xQ_3-yP_3$. The limit cycle is given by
\[
\gamma=\bigl\{(x,y)\in\mathbb R^2 :
H_2(x,y)^{k+1}=A_{2k}(x,y)\bigr\}\setminus\{(0,0)\}.
\]
\end{itemize}
\end{lemma}

\begin{proof}
By Theorem~\ref{general} and Lemma~\ref{extension}, the limit cycle $\gamma$ gives a real rational solution $R$ satisfying
\[
hR'-2pR=2\lambda,\qquad R(s)>0 \ \text{on} \  \mathbb R,
\]
with
\begin{equation}\label{cubic-rational-expand}
    R(s)=\frac{C}{s^2}+O\left(\frac{1}{s^3}\right),
    \quad s\to\infty
\end{equation}
for some $C>0$. Since $R$ is nonzero and tends to zero at infinity, it has at least one finite pole. By Lemma~\ref{polebound}, every such pole is a zero of $h$.

Since $P_3(0,1)=-g(\pi/2)\neq0$, we have $\deg p=3$. Thus $h=q-sp$ has degree four, and
\[
    \frac{2p(s)}{h(s)}
    =-\frac{2}{s}+O\left(\frac{1}{s^2}\right),
    \quad s\to\infty.
\]
Suppose first that the four zeros of $h$ are distinct. Since $h$ has real coefficients and no real zeros by Lemma~\ref{reduction}, they must be two pairs of complex conjugate zeros. Let $\alpha$ be a pole of $R$ of order $j$. Since $\alpha$ is a simple zero of $h$, Lemma~\ref{polebound} with $n=3$ and $\nu=1$ gives $2p(\alpha)=-jh'(\alpha)$. The residue formula for a simple pole then yields
\begin{equation}\label{residue-1}
    \operatorname*{Res}_{s=\alpha}\frac{2p(s)}{h(s)}
    =\frac{2p(\alpha)}{h'(\alpha)}=-j.
\end{equation}
Moreover, since $h$ has four distinct zeros and $\deg p<\deg h$, we can write
\[
    \frac{2p(s)}{h(s)}
    =\sum_{h(\beta)=0}\frac{r_\beta}{s-\beta},
    \qquad
    r_\beta=\operatorname*{Res}_{s=\beta}\frac{2p(s)}{h(s)}.
\]
Multiplying by $s$ and letting $s\to\infty$, we have $s/(s-\beta) \to 1$ for each $\beta$. Thus the expansion of $2p/h$ at infinity gives
\begin{equation}\label{residue-2}
    \sum_{h(\beta)=0}r_\beta
    =\lim_{s\to\infty}\frac{2s\,p(s)}{h(s)}
    =-2.
\end{equation}
Since $R$ has real coefficients, the two poles in each pair of complex conjugate poles have the same order. If $R$ has poles at both pairs of complex conjugate zeros of $h$, with respective orders $j,\ell\ge1$, then \eqref{residue-1} and \eqref{residue-2} give $-2j-2\ell=-2$, which is impossible. Thus exactly one of the two pairs of complex conjugate zeros of $h$ consists of the poles of $R$. If $h$ has a multiple zero, it has a single pair of complex conjugate zeros, each of multiplicity two. These are precisely the finite poles of $R$.

Let $\alpha$ and $\overline{\alpha}$ be the two poles of $R$, and write their common order as $k+1$, where $k\ge0$ is an integer.
{Write $R=A/B$, where $A,B\in\R[s]$ are coprime and $B$ is monic. Since $\alpha$ and $\overline{\alpha}$ are the only poles of $R$, both of order $k+1$, we have $B=H^{k+1}$, where
\[
 H(s)=(s-\alpha)(s-\overline{\alpha}),\qquad H\mid h.
\]
It follows from~\eqref{cubic-rational-expand} that $\deg A=2k$ and the leading coefficient of $A$ is $C$.}
Both $H$ and $R$ are positive on $\mathbb R$, so $A$ is positive there as well. Homogenizing $A$ and $H$ to their respective degrees therefore gives positive definite forms $A_{2k}$ and $H_2$. These forms are coprime because $A$ and $H$ are coprime and neither homogenization has a factor $x$.

By Theorem~\ref{general}, the nonzero real solutions of $H_2^{k+1}=A_{2k}$ form exactly the limit cycle $\gamma$. Finally, $xQ_3-yP_3$ is the degree-four homogenization of $h$, so $H\mid h$ gives $H_2\mid xQ_3-yP_3$.
\end{proof}

To derive the cubic normal form, we examine the highest Fourier frequency of the positive trigonometric polynomial associated with the algebraic limit cycle. {For a similar argument, see Gasull et al.~\cite[proof of Corollaries~9 and~10]{GGV-2017-JDE}.} The following lemma relates the highest Fourier frequency of the trigonometric polynomial solution to the coefficients of the angular equation and gives a criterion for a homogeneous polynomial to be coprime to $u^2+v^2$.

\begin{lemma}\label{lem:cubic-harmonics}
Let $a>b\ge0$ and $\lambda\ne0$, and set
\[
g(\theta)=a+b\cos 2\theta,\qquad
f(\theta)=c+d_0\cos 2\theta+e_0\sin 2\theta.
\]
Suppose that a positive real trigonometric polynomial
\[
T(\theta)=\sum_{j=-\ell}^{\ell} t_j e^{2ij\theta},
\qquad t_{-j}=\overline{t_j},\quad t_\ell\ne0,
\]
satisfies
\begin{equation}\label{fourier-ode}
    gT'=2fT+2\lambda.
\end{equation}
Then
\[
d_0=0,\qquad e_0=-\ell b,\qquad \lambda c<0.
\]
If $b=0$, then $\ell=0$ and $T\equiv-\lambda/c$. Moreover, for any nonzero real homogeneous polynomial $A_{2k}(u,v)$ of degree $2k$, the highest Fourier frequency of $A_{2k}(\cos\theta,\sin\theta)$ is $2k$ if and only if $\gcd(A_{2k},u^2+v^2)=1$.
\end{lemma}

\begin{proof}
Euler's formula gives
\[
g(\theta)
=a+\frac{b}{2}\bigl(e^{2i\theta}+e^{-2i\theta}\bigr), \qquad
2f(\theta)
=2c+(d_0-ie_0)e^{2i\theta}+(d_0+ie_0)e^{-2i\theta}.
\]
The coefficient of $e^{2i\ell\theta}$ is $t_\ell$ in $T$ and $2i\ell t_\ell$ in $T'$. Comparing the coefficients of $e^{2i(\ell+1)\theta}$ on both sides of \eqref{fourier-ode} therefore gives
\[
ib\ell t_\ell=(d_0-ie_0)t_\ell.
\]
{For $\ell\geq1$, since $t_\ell\neq0$, comparing real and imaginary parts gives $d_0=0$ and $e_0=-\ell b$. When $\ell=0$, we have $T(\theta)\equiv t_0>0$, and the above identity reduces to $(d_0-ie_0)t_0=0$, so $d_0=e_0=0$. Thus, in both cases, }
\[
f=c-\ell b\sin 2\theta=c+\frac{\ell}{2}g'.
\]
Using this expression for $f$, we divide \eqref{fourier-ode} by $2gT$ and integrate the resulting equation over $[0,2\pi]$. Since $g\ge a-b>0$ and $T>0$, we obtain
\[
c\int_0^{2\pi}\frac{d\theta}{g}
+\lambda\int_0^{2\pi}\frac{d\theta}{gT}
=\frac12\int_0^{2\pi}\frac{T'}{T}\,d\theta
-\frac{\ell}{2}\int_0^{2\pi}\frac{g'}{g}\,d\theta
=0,
\]
where the last equality follows from the periodicity of $T$ and $g$. Both integrals on the left-hand side of the first equality are positive, so $\lambda\ne0$ implies $\lambda c<0$.

If $b=0$, then \eqref{fourier-ode} reduces to $aT'=2cT+2\lambda$. Since $c\ne0$, the general solution is
\[
T(\theta)=-\frac{\lambda}{c}+Ce^{\frac{2c\theta}{a}},
\]
where $C$ is an arbitrary real constant. Since $T$ is $2\pi$-periodic, we have $C=0$. Hence $T\equiv-\lambda/c$
and $\ell=0$.

It remains to relate the highest Fourier frequency of $A_{2k}(\cos\theta,\sin\theta)$ to coprimality with $u^2+v^2$. For $k=0$, the assertion follows because $A_0$ is a nonzero constant. Suppose $k\ge1$ and set $z=u+iv$ and $w=u-iv$, so that $u^2+v^2=zw$. Since this linear change of coordinates preserves homogeneity, we can write
\[
A_{2k}(u,v)=\sum_{j=0}^{2k}a_j z^j w^{2k-j}.
\]
Since $A_{2k}$ has real coefficients, $a_{2k-j}=\overline{a_j}$ for $0\le j\le 2k$. On the unit circle, $z=e^{i\theta}$ and $w=e^{-i\theta}$, so
\[
A_{2k}(\cos\theta,\sin\theta)
=\sum_{j=0}^{2k}a_j e^{2i(j-k)\theta}.
\]
The Fourier coefficients at frequencies $2k$ and $-2k$ are $a_{2k}$ and $a_0=\overline{a_{2k}}$, respectively, so they vanish together. Every monomial in the expansion of $A_{2k}$ except $z^{2k}$ and $w^{2k}$ is divisible by $zw=u^2+v^2$. Thus $u^2+v^2$ divides $A_{2k}$ exactly when the frequencies $\pm2k$ are absent. Since $u^2+v^2$ is irreducible in $\mathbb R[u,v]$, the highest Fourier frequency is $2k$ if and only if $\gcd(A_{2k},u^2+v^2)=1$.
\end{proof}

In constructing the algebraic limit cycle in the cubic normal form, we seek a homogeneous polynomial of degree $2k$ satisfying a linear differential equation. The following lemma shows that there is a unique such polynomial and that it is positive definite.

\begin{lemma}\label{lem:cubic-construction}
Let $k$ be a nonnegative integer and suppose that $a>b\ge0$ and $\lambda c<0$. Define the differential operator
\[
    \mathcal W=(b-a)v\,\partial_u+(a+b)u\,\partial_v.
\]
Then there is a unique real homogeneous polynomial $A_{2k}(u,v)$ of degree $2k$ satisfying
\begin{equation}\label{construction-equation}
    (\mathcal W-2c)A_{2k}=2\lambda(u^2+v^2)^k.
\end{equation}
Furthermore, this polynomial is positive definite.
\end{lemma}

\begin{proof}
For $\xi=(u,v)^T$, the vector field defining $\mathcal W$ is $\dot{\xi}=M\xi$, where
\[
    M=\begin{pmatrix}
        0 & b-a\\
        a+b & 0
    \end{pmatrix}.
\]
Set $\omega=\sqrt{a^2-b^2}>0$ and $\varepsilon=\operatorname{sgn}(c)$. Since $M^2=-\omega^2E$, we have, for every $n\ge0$,
\[
    M^{2n}=(-1)^n\omega^{2n}E,\qquad
    M^{2n+1}=(-1)^n\omega^{2n}M.
\]
Expanding the fundamental matrix $e^{tM}$ of the linear system $\dot{\xi}=M\xi$ in a power series and grouping the even and odd powers of $t$, we obtain
\[
\begin{aligned}
    e^{tM}
    &=\sum_{n=0}^{\infty}\frac{t^{2n}M^{2n}}{(2n)!}
      +\sum_{n=0}^{\infty}\frac{t^{2n+1}M^{2n+1}}{(2n+1)!}\\
    &=\left(\sum_{n=0}^{\infty}
        \frac{(-1)^n(\omega t)^{2n}}{(2n)!}\right)E
      +\frac{1}{\omega}\left(\sum_{n=0}^{\infty}
        \frac{(-1)^n(\omega t)^{2n+1}}{(2n+1)!}\right)M\\
    &=\cos(\omega t)E+\frac{\sin(\omega t)}{\omega}M.
\end{aligned}
\]
Thus both $e^{tM}$ and $e^{\varepsilon tM}$ are bounded and periodic with period $\tau=2\pi/\omega$.

{To derive an integral representation for $A_{2k}$ in \eqref{construction-equation}, set $(u(t),v(t))^T=e^{\varepsilon tM}\xi$. The choice $\varepsilon=\sgn(c)$ ensures that the integrating factor $e^{-2\varepsilon ct}=e^{-2|c|t}$ decays exponentially as $t\to\infty$. Indeed, for any polynomial solution $A$ of~\eqref{construction-equation}, the chain rule gives
\[
 \frac{d}{dt}\left(e^{-2|c|t}A(e^{\varepsilon tM}\xi)\right)
 =2\lambda\varepsilon e^{-2|c|t}
 \bigl(u(t)^2+v(t)^2\bigr)^k.
\]
Since $A(e^{\varepsilon tM}\xi)$ is continuous and periodic in $t$ for each fixed $\xi$, it is bounded. Hence integrating over $[0,\infty)$ leads us to define
\begin{equation}\label{integral-A}
 A_{2k}(\xi)
 =-2\lambda\varepsilon\int_0^\infty
 e^{-2|c|t}\|e^{\varepsilon tM}\xi\|^{2k}\,dt,
\end{equation}
where $\|\cdot\|$ denotes the Euclidean norm on $\R^2$.  } Clearly, $\|e^{\varepsilon tM}\xi\|^{2k}$ is a real homogeneous polynomial of degree $2k$ in $(u,v)$ whose coefficients are bounded and $\tau$-periodic in $t$, so we may write
\[
    q_t(\xi):=\|e^{\varepsilon tM}\xi\|^{2k}
    =\sum_{j=0}^{2k}\gamma_j(t)u^jv^{2k-j},
\]
with $q_t\equiv 1$ when $k=0$. Each coefficient $\gamma_j(t)$ is a polynomial in the entries of $e^{\varepsilon tM}$. Since these entries are bounded in $t$, each $\gamma_j$ satisfies $|\gamma_j(t)|\le C_j$ for all $t\ge 0$, where $C_j>0$ is independent of $t$. Since $c\ne0$,
\[
    \int_0^\infty e^{-2|c|t}|\gamma_j(t)|\,dt
    \le C_j\int_0^\infty e^{-2|c|t}\,dt
    =\frac{C_j}{2|c|}<\infty.
\]
We may thus integrate the finite sum term by term in \eqref{integral-A} to obtain a real homogeneous polynomial.

Finally, $\lambda c<0$ gives $-2\lambda\varepsilon>0$. The invertibility of $e^{\varepsilon tM}$ ensures that $\|e^{\varepsilon tM}\xi\|^{2k}>0$ for all $t\ge0$ and $\xi\ne(0,0)$. Hence $A_{2k}(\xi)>0$ away from the origin, so $A_{2k}$ is positive definite and has degree $2k$. In particular, when $k=0$, \eqref{integral-A} gives $A_0=-\lambda/c>0$.

We next verify that $A_{2k}$ satisfies \eqref{construction-equation}. Set $E_t=e^{\varepsilon tM}$ and $p(\xi)=\|\xi\|^{2k}$, so that $q_t(\xi)=p(E_t\xi)$. By the chain rule,
\[
    \partial_t q_t(\xi)
    =\nabla p(E_t\xi)\cdot\frac{d}{dt}(E_t\xi)
    =\varepsilon\nabla p(E_t\xi)\cdot ME_t\xi,
    \qquad
    \nabla_\xi q_t(\xi)=E_t^T\nabla p(E_t\xi).
\]
Since $\mathcal W$ is the directional derivative along $M\xi$, and $E_t=e^{\varepsilon tM}$ commutes with $M$, we have
\[
\begin{aligned}
    \mathcal Wq_t(\xi)
    =\nabla_\xi q_t(\xi)\cdot M\xi
    =\nabla p(E_t\xi)\cdot E_tM\xi
     =\nabla p(E_t\xi)\cdot ME_t\xi.
\end{aligned}
\]
Comparing the two derivatives gives
\begin{equation}\label{qt-identity}
    \partial_t q_t(\xi)=\varepsilon\mathcal Wq_t(\xi).
\end{equation}
The coefficient integrals in \eqref{integral-A} converge absolutely, so we may apply $\mathcal W$ to the finite monomial expansion term by term of \eqref{integral-A}. Using \eqref{qt-identity} and $\varepsilon^2=1$, we obtain
\[
\begin{aligned}
    \mathcal WA_{2k}(\xi)
    &=-2\lambda\varepsilon\int_0^\infty
      e^{-2|c|t}\mathcal Wq_t(\xi)\,dt %\\ &
    =-2\lambda\int_0^\infty
      e^{-2|c|t}\partial_t q_t(\xi)\,dt.
\end{aligned}
\]
For each fixed $\xi$, the boundedness of $E_t$ implies that $q_t(\xi)$ is bounded in $t$. Hence $e^{-2|c|t}q_t(\xi)\to0$ as $t\to\infty$. Since $q_0(\xi)=(u^2+v^2)^k$, integration by parts gives
\[
\begin{aligned}
    \int_0^\infty e^{-2|c|t}\partial_t q_t(\xi)\,dt
    &=\left[e^{-2|c|t}q_t(\xi)\right]_0^\infty
      +2|c|\int_0^\infty e^{-2|c|t}q_t(\xi)\,dt\\
    &=-(u^2+v^2)^k
      +2|c|\int_0^\infty e^{-2|c|t}q_t(\xi)\,dt.
\end{aligned}
\]
Substituting it into the expression for $\mathcal WA_{2k}$ yields
\[
\begin{aligned}
    \mathcal WA_{2k}(\xi)
    &=2\lambda(u^2+v^2)^k
      -4\lambda|c|\int_0^\infty e^{-2|c|t}q_t(\xi)\,dt%\\
%    &
=2\lambda(u^2+v^2)^k+2cA_{2k}(\xi),
\end{aligned}
\]
where the last equality follows from \eqref{integral-A} and $c\varepsilon=|c|$. This proves \eqref{construction-equation}.

For uniqueness, let $B$ be the difference of two real homogeneous polynomial solutions of degree $2k$ of \eqref{construction-equation}. Then $\mathcal WB=2cB$. For each $\xi\in\mathbb R^2$, the chain rule gives
\[
    \frac{d}{dt}B(e^{tM}\xi)
    =\nabla B(e^{tM}\xi)\cdot Me^{tM}\xi
    =(\mathcal WB)(e^{tM}\xi)
    =2cB(e^{tM}\xi).
\]
Thus $B(e^{tM}\xi)=e^{2ct}B(\xi)$. Taking $t=\tau=2\pi/\omega$ and using $e^{\tau M}=E$, we obtain
\[
    (e^{2c\tau}-1)B(\xi)=0.
\]
Since $c\ne0$ and $\tau>0$, the factor $e^{2c\tau}-1$ is nonzero. Hence $B\equiv0$, which proves uniqueness.
\end{proof}

We next establish two properties of the polynomial constructed in Lemma~\ref{lem:cubic-construction}.

\begin{lemma}\label{lem:cubic-irreducibility}
Assume that the hypotheses of Lemma~\textup{\ref{lem:cubic-construction}} hold and that $k=0$ whenever $b=0$. Let $A_{2k}$ be the solution of~\eqref{construction-equation}. Then its restriction to the unit circle, $T_k(\theta)=A_{2k}(\cos\theta,\sin\theta)$, satisfies
\[
 (a+b\cos 2\theta)T_k'
 =2(c-kb\sin 2\theta)T_k+2\lambda.
\]
Moreover,
\begin{equation}\label{cubic-AU-coprime}
 \gcd(A_{2k},u^2+v^2)=1\quad\text{in }\C[u,v].
\end{equation}
\end{lemma}

\begin{proof}
In polar coordinates, the operator $\W$ in Lemma~\ref{lem:cubic-construction} takes the form
\[
 \W=br\sin 2\theta\,\partial_r+(a+b\cos 2\theta)\partial_\theta.
\]
By homogeneity, $A_{2k}(r\cos\theta,r\sin\theta)=r^{2k}T_k(\theta)$. Applying $\W$ to this expression and setting $r=1$ in~\eqref{construction-equation} yields the stated equation for $T_k$.

It remains to prove~\eqref{cubic-AU-coprime}. For $k=0$, the conclusion follows immediately from $A_0=-\lambda/c\neq0$. Suppose now that $k>0$, so that $b>0$. Assume for contradiction that $\gcd(A_{2k},u^2+v^2)\neq1$ in $\C[u,v]$. Then at least one of the factors $u+iv$ and $u-iv$ divides $A_{2k}$. Since $A_{2k}$ has real coefficients, it must be divided by both of the two factors. Let $d$ be the largest positive integer such that $(u^2+v^2)^d$ divides $A_{2k}$. Then $1\leq d\leq k$ and
\[
 A_{2k}=(u^2+v^2)^d B,
\]
where $(u^2+v^2)\nmid B$. Substituting this expression into~\eqref{construction-equation} and using $\W(u^2+v^2)=4buv$, we obtain
\[
 4dbuvB+(u^2+v^2)(\W-2c)B
 =2\lambda(u^2+v^2)^{k-d+1}.
\]
Since $k-d+1\geq1$, $db\neq0$ and $\gcd(u^2+v^2,uv)=1$, it follows that $(u^2+v^2)\mid B$, contradicting the maximality of $d$.
\end{proof}

Having the above preparation, we can now prove Theorem~\ref{cubic}.

\begin{proof}[\bf{Proof of Theorem~\ref{cubic}}]
We prove Theorem~\ref{cubic} in five steps. In Steps~1 and~2, we derive the normal form from the existence of an algebraic limit cycle. Conversely, starting from the normal form, we construct the invariant algebraic curve in Step~3, determine the period and stability of its unique limit cycle in Step~4, and prove that the algebraic limit cycle has degree $2k+2$ in Step~5.

\medskip
\noindent\textit{Step $1$. Normalize $H_2$ and decompose the cubic terms.} 
Suppose that system~\eqref{sys} with $n=3$ has an algebraic limit cycle $\gamma$. By Lemma~\ref{lem:cubic-denominator}, $\gamma$ is the nonzero real zero set of $H_2^{k+1}-A_{2k}$, where $H_2$ and $A_{2k}$ are coprime positive definite homogeneous polynomials of degrees $2$ and $2k$, respectively. Write $H_2(\xi)=\xi^TS\xi$, where $\xi=(x,y)^T$ and $S$ is symmetric and positive definite. Choose a invertible real matrix $L$ such that $L^TSL=E$. Under the invertible real linear change of variables $\xi=Lw$, where $w=(u,v)^T$, we have
\[
    H_2(Lw)=u^2+v^2.
\]
This change preserves the linear part $\lambda E$, the homogeneity of the cubic part, and the positive definiteness and coprimality of the defining polynomials $H_2$ and $A_{2k}$. Keeping the notation $A_{2k}$ for the transformed polynomial, we obtain
\[
    (u^2+v^2)^{k+1}=A_{2k}(u,v)\quad\text{on }\gamma,
    \qquad \gcd(A_{2k},u^2+v^2)=1.
\]

Let $Z_3=(P_3,Q_3)^T$ be the original cubic part. Lemma~\ref{lem:cubic-denominator} also gives $xQ_3-yP_3=H_2B_2$ for some homogeneous quadratic polynomial $B_2$. The transformed cubic part is $\widetilde Z_3(w)=L^{-1}Z_3(Lw)$, so
\[
    \det\bigl(w,\widetilde Z_3(w)\bigr)
    =\frac{\det\bigl(Lw,Z_3(Lw)\bigr)}{\det L}
    =\frac{(u^2+v^2)B_2(Lw)}{\det L}.
\]
Denoting the transformed components again by $P_3,Q_3$, we see that $u^2+v^2$ divides $uQ_3-vP_3$. The identity
\[
    u(uP_3+vQ_3)=(u^2+v^2)P_3+v(uQ_3-vP_3)
\]
and $\gcd(u,u^2+v^2)=1$ show that $u^2+v^2$ also divides $uP_3+vQ_3$. Thus the two quotients
\[
 \widehat F=\frac{uP_3+vQ_3}{u^2+v^2},\qquad
 \widehat G=\frac{uQ_3-vP_3}{u^2+v^2}
\]
are homogeneous quadratic polynomials, and the system takes the form
\[
 \dot u=\lambda u+u\widehat F-v\widehat G,\qquad
 \dot v=\lambda v+v\widehat F+u\widehat G.
\]

\medskip
\noindent\textit{Step $2$. Determine the normal form.}
For the system in Step~1, the angular velocity is
\[
 \dot\theta=\frac{u\dot v-v\dot u}{u^2+v^2}
 =\widehat G(u,v)
 =r^2\widehat G(\cos\theta,\sin\theta).
\]
Since the transformed system has a closed orbit, Lemma~\ref{angle} implies that $\widehat G(\cos\theta,\sin\theta)$ never vanishes. By homogeneity, $\widehat G$ is either positive definite or negative definite. If $\widehat G$ is negative definite, replacing $v$ by $-v$ reverses the angular velocity and makes the angular quadratic positive definite.

After a reflection if necessary, we may assume that $\widehat G$ is positive definite. Let $\gamma_1\geq\gamma_2>0$ be the eigenvalues of the symmetric matrix representing $\widehat G$. A rotation of the coordinate axes then puts $\widehat G$ in the diagonal form $\gamma_1u^2+\gamma_2v^2$. With $a=(\gamma_1+\gamma_2)/2$ and $b=(\gamma_1-\gamma_2)/2$, we obtain
\[
 \widehat G=(a+b)u^2+(a-b)v^2,\qquad a>b\geq0.
\]
Write
\[
 \widehat F=c(u^2+v^2)+d_0(u^2-v^2)+2e_0uv.
\]
Restricting $\widehat F$ and $\widehat G$ to the unit circle gives
\[
 f(\theta)=c+d_0\cos2\theta+e_0\sin2\theta,\qquad
 g(\theta)=a+b\cos2\theta>0.
\]
For $n=3$ and $\rho=r^2$, equation~\eqref{rho} becomes
\begin{equation}\label{cubic-orbit-equation}
    g(\theta)\rho'=2f(\theta)\rho+2\lambda.
\end{equation}
On $\gamma$, dividing $(u^2+v^2)^{k+1}=A_{2k}(u,v)$ by $r^{2k}$ and using homogeneity gives
\[
    \rho=T(\theta):=A_{2k}(\cos\theta,\sin\theta)>0.
\]
Thus $T$ satisfies \eqref{cubic-orbit-equation}.

Since $A_{2k}$ is coprime to $u^2+v^2$, Lemma~\ref{lem:cubic-harmonics} shows that the highest Fourier frequency of $T$ is $2k$. The coefficient relations in that lemma then give
\[
    d_0=0,\qquad e_0=-kb,\qquad \lambda c<0.
\]
Hence
\[
 \widehat F=c(u^2+v^2)-2kbuv=F_k,\qquad
 \widehat G=G.
\]
If $b=0$, Lemma~\ref{lem:cubic-harmonics} also gives
$T\equiv-\lambda/c$, so its highest frequency is zero and $k=0$. This gives the normal form~\eqref{normal} with parameters satisfying~\eqref{parameters}.

\medskip
\noindent\textit{Step $3$. Construct the invariant algebraic curve.} 
Conversely, suppose that the system has the normal form~\eqref{normal} with parameters satisfying~\eqref{parameters}, taking $k=0$ when $b=0$. By Lemma~\ref{lem:cubic-construction}, equation \eqref{construction} has a unique real homogeneous polynomial solution $A_{2k}$ of degree $2k$, and this solution is positive definite. Set
\[
    \Phi_k(u,v)=(u^2+v^2)^{k+1}-A_{2k}(u,v),\qquad
    T_k(\theta)=A_{2k}(\cos\theta,\sin\theta).
\]
By homogeneity,
\[
    \Phi_k(r\cos\theta,r\sin\theta)
    =r^{2k}\bigl(r^2-T_k(\theta)\bigr).
\]
For the normal form, $f=c-kb\sin 2\theta$ and $g=a+b\cos 2\theta$. Lemma~\ref{lem:cubic-irreducibility} gives
\[
    gT_k'=2fT_k+2\lambda.
\]
Along any solution with $r>0$, we therefore have
\[
\begin{aligned}
    \frac{d}{dt}\bigl(r^2-T_k(\theta)\bigr)
    &=2r^2(\lambda+r^2f)-r^2gT_k'%\\
%    &
=2r^2f\bigl(r^2-T_k(\theta)\bigr).
\end{aligned}
\]
Since $F_k=r^2f$ and $\dot r=r(\lambda+F_k)$, the product rule gives
\[
    \mathcal X\Phi_k
    =\bigl(2k\lambda+2(k+1)F_k\bigr)\Phi_k,
\]
where $\mathcal X$ is the vector field associated to \eqref{normal}. Both sides are polynomials, so the identity holds at the origin as well. This proves invariance and gives the cofactor of $\Phi_k$.

\medskip
\noindent\textit{Step $4$. The algebraic limit cycle and its dynamics.} 
By Step~3, the nonzero real zero set of $\Phi_k$ is the invariant curve
\[
    \gamma_k:\
    (u,v)=\sqrt{T_k(\theta)}\,(\cos\theta,\sin\theta),
    \qquad 0\le\theta\le2\pi.
\]
Since $T_k$ is smooth, positive, and $2\pi$-periodic, $\gamma_k$ is a simple closed curve. On $\gamma_k$, $\dot\theta=gT_k>0$, so it is a periodic orbit. For $k\ge1$, the origin is an additional isolated real zero of $\Phi_k$, since $r^2=T_k(\theta)>0$ on $\gamma_k$. For $k=0$, $\Phi_0(0,0)=-A_0\ne0$.

    Since $g$ is positive and $\pi$-periodic, we have $\int_0^{2\pi}(g'/g)\,d\theta=0$. Using $f=c+kg'/2$ and substituting $s=\tan\theta$ on $(-\pi/2,\pi/2)$, we obtain
    \[
    I=\int_0^{2\pi}\frac{f(\theta)}{g(\theta)}\,d\theta
    =c\int_0^{2\pi}\frac{d\theta}{a+b\cos 2\theta}
    =2c\int_{-\infty}^{\infty}\frac{ds}{(a+b)+(a-b)s^2}
    =\frac{2\pi c}{\sqrt{a^2-b^2}}.
    \]
    Since $\sigma=1$ and $\lambda c<0$, we have $\lambda\sigma I<0$. By Lemma~\ref{angle} and Proposition~\ref{dynamics}, $\gamma_k$ is the unique periodic orbit and is a hyperbolic limit cycle, stable for $\lambda>0$ and unstable for $\lambda<0$. For $n=3$, formula~\eqref{multiplier} gives
    \[
    T_*=-\frac{I}{\lambda}
    =-\frac{2\pi c}{\lambda\sqrt{a^2-b^2}},\qquad
    \mu=e^{-2\lambda T_*}
    =\exp\left(\frac{4\pi c}{\sqrt{a^2-b^2}}\right).
    \]

\medskip
\noindent\textit{Step $5$. The degree of the algebraic limit cycle.} 
On the limit cycle $\gamma_k$ constructed in Step~4, we have
\[
 u^2=R(s):=\frac{A_{2k}(1,s)}{(1+s^2)^{k+1}},
 \qquad s=\frac{v}{u},\quad u\neq0.
\]
By Lemma~\ref{reduction}, $R$ satisfies the slope equation~\eqref{rational} for the normal form~\eqref{normal} on an open interval and hence identically in $\R(s)$. By~\eqref{cubic-AU-coprime}, this fraction is in reduced form. Since $A_{2k}(0,1)>0$, the numerator has degree $2k$.

For $k>0$, Proposition~\ref{prop:alc-degree} gives $\delta=1$. The same holds for $k=0$, since $R$ has only simple poles at $s=\pm i$. It follows again from Proposition~\ref{prop:alc-degree} that $\Phi_k$ is irreducible over $\C$ and $\deg\gamma_k=2k+2$.

The invertible real linear changes of variables in Steps~1 and~2 preserve polynomial degree and irreducibility. Since these changes conjugate the flows without changing the time parameter, the corresponding limit cycles have the same least period, nontrivial Floquet multiplier, and stability.

It completes the proof of the theorem.
\end{proof}

\begin{remark}
For fixed parameters satisfying \eqref{parameters}, write
\[
    A_{2k}(u,v)=\sum_{j=0}^{2k}\alpha_j u^{2k-j}v^j,
    \qquad \alpha_{-1}=\alpha_{2k+1}=0.
\]
Substituting this expansion into \eqref{construction} and comparing coefficients of $u^{2k-j}v^j$ gives
\begin{equation}\label{linear-A}
    (a+b)(j+1)\alpha_{j+1}
    -(a-b)(2k-j+1)\alpha_{j-1}
    -2c\alpha_j
    =
    \begin{cases}
        2\lambda\displaystyle\binom{k}{j/2}, & j \text{ even},\\[4pt]
        0, & j \text{ odd},
    \end{cases}
\end{equation}
for $0\le j\le 2k$. By Lemma~\textup{\ref{lem:cubic-construction}}, this system has a unique solution, so its $(2k+1)\times(2k+1)$ coefficient matrix is invertible. Solving \eqref{linear-A} therefore determines the defining polynomial $\Phi_k=(u^2+v^2)^{k+1}-A_{2k}$. Lemma~\textup{\ref{lem:cubic-construction}} also guarantees that $A_{2k}$ is positive definite.
\end{remark}

Finally, we examine how the parameters in~\eqref{normal} may vary under real linear equivalence.

\begin{corollary}
{Consider two systems~\eqref{normal} with parameters $(\lambda,k,a,b,c)$ and $(\lambda',k',a',b',c')$ satisfying~\eqref{parameters}.} They are linearly equivalent over $\R$ if and only if
\[
 \lambda'=\lambda,\qquad k'=k,\qquad
 (a',b',c')=d(a,b,c)\quad\text{for some }d>0.
\]
Thus we may set $a=1$, and each equivalence class is uniquely determined by $(\lambda,k,b/a,c/a)$.
\end{corollary}

{
\begin{proof}
Let $J=\left(\begin{smallmatrix}0&-1\\1&0\end{smallmatrix}\right)$ and write the two systems as
\begin{subequations}
\begin{align}
 \dot\xi&=\lambda\xi+F_k(\xi)\xi+G(\xi)J\xi,
 \label{eq:normal-xi}\\
 \dot w&=\lambda'w+F'_{k'}(w)w+G'(w)Jw,
 \label{eq:normal-w}
\end{align}
\end{subequations}
where primes denote the parameters and quadratic forms in~\eqref{eq:normal-w}. Suppose that an invertible real linear change of variables $\xi=Lw$ transforms~\eqref{eq:normal-xi} into~\eqref{eq:normal-w}. Comparing their linear parts gives $\lambda'=\lambda$.

By Theorem~\ref{cubic}, the two systems have unique algebraic limit cycles $\gamma$ and $\gamma'$, respectively. The corresponding defining polynomials
\[
 \Phi_k(\xi)=(\xi^T\xi)^{k+1}-A_{2k}(\xi),\qquad
 \Phi'_{k'}(w)=(w^Tw)^{k'+1}-A'_{2k'}(w)
\]
are both irreducible over $\C$. The change of variables $\xi=Lw$ gives $\gamma'=L^{-1}\gamma$, so
\[
 \Phi_k(Lw)=\Phi'_{k'}(w)=0
 \quad\text{for all }w\in\gamma'.
\]
Since $L$ is invertible, $\Phi_k(Lw)$ remains irreducible over $\C$. As shown in the introduction, the irreducible polynomial defining an algebraic limit cycle is unique up to a nonzero constant factor. Hence
\[
 \Phi_k(Lw)=\alpha\Phi'_{k'}(w)
 \quad\text{for some }\alpha\in\R\setminus\{0\}.
\]
The two polynomials have the same degree, so $2k+2=2k'+2$ and hence $k'=k$. Comparing their highest homogeneous parts yields
\[
 (w^TL^TLw)^{k+1}=\alpha(w^Tw)^{k+1}.
\]
Since both quadratic forms are positive definite, $\alpha>0$ and $L^TL=dE$, where $d=\alpha^{1/(k+1)}>0$. Thus $L=\sqrt{d}\,O$ for some orthogonal matrix $O$.

Substituting $\xi=\sqrt{d}\,Ow$ into~\eqref{eq:normal-xi} and using the identity $O^TJO=(\det O)J$ together with the quadratic homogeneity of $F_k$ and $G$, we obtain
\[
 \dot w=\lambda w+dF_k(Ow)w+d(\det O)G(Ow)Jw.
\]
Since $w$ and $Jw$ are linearly independent for $w\neq0$, comparison with~\eqref{eq:normal-w} gives
\begin{equation}\label{eq:quadratic-transform}
 F'_k(w)=dF_k(Ow),\qquad
 G'(w)=d(\det O)G(Ow).
\end{equation}
Since $O$ is orthogonal, $\det O=\pm1$. As both $G$ and $G'$ are positive definite and $d>0$, the second identity in~\eqref{eq:quadratic-transform} implies that $\det O>0$. Hence $\det O=1$ and $G'(w)=dG(Ow)$.

To determine the relation between $(a,b,c)$ and $(a',b',c')$, consider the symmetric matrices associated with the quadratic forms $G$ and $F_k$,
\[
 M_G=\operatorname{diag}(a+b,a-b),\qquad
 M_{F_k}=\begin{pmatrix}
 c & -kb\\
 -kb & c
 \end{pmatrix}.
\]
Since $\det O=1$ and $O^T=O^{-1}$, the identities in~\eqref{eq:quadratic-transform} imply that the corresponding matrices in~\eqref{eq:normal-w} satisfy
\begin{equation}\label{eq:MGMF}
 M_{G'}=O^{-1}(dM_G)O,\qquad
 M_{F'_k}=O^{-1}(dM_{F_k})O.
\end{equation}
The first identity in~\eqref{eq:MGMF} shows that $M_{G'}$ and $dM_G$ have the same eigenvalues. Since $b,b'\geq0$ and $d>0$, comparing these eigenvalues gives
\[
 a'+b'=d(a+b),\qquad a'-b'=d(a-b),
\]
so $a'=da$ and $b'=db$. Taking traces in the second identity of~\eqref{eq:MGMF} yields $2c'=2dc$ and hence $c'=dc$.

Conversely, the stated parameter relations imply $F'_k=dF_k$ and $G'=dG$, so the change of variables $\xi=\sqrt{d}\,w$ transforms~\eqref{eq:normal-xi} into~\eqref{eq:normal-w}. Taking $d=1/a$ normalizes $(a,b,c)$ to $(1,b/a,c/a)$. Since $a=a'=1$ forces $d=1$, the normalized parameters are unique.
\end{proof}
}

\section{Proof of Theorem~\ref{thm:alc-degrees}}\label{sec:alc-degrees}

\begin{proof}[\normalfont\bfseries Proof of Theorem~\ref{thm:alc-degrees}]
Fix an odd integer $n\geq3$ and $\lambda\neq0$.
Let $\gamma$ be an algebraic limit cycle of system~\eqref{sys}
and use the notation of Proposition~\ref{prop:alc-degree}.
If $A$ is constant, then $\deg\gamma$ is a positive even divisor
of $n-1$. In this case $C^h$ is a nonzero constant, so the curve
$D^h-C^h=0$ does not pass through the origin.
If $\deg A=2k>0$, then $\deg\gamma=n-1+2k$, and both $C^h$ and
$D^h$ vanish at the origin.

It remains to realize each of these degrees. By Lemma~\ref{angle}
and Proposition~\ref{dynamics}, each periodic orbit constructed
below is hyperbolic and is the only periodic orbit of the
corresponding system. In both constructions, we use coordinates
$(u,v)$ and write $\E=u\partial_u+v\partial_v$ as before.

\medskip
\noindent\textit{Positive even divisors of $n-1$.} 
Let $m$ be a positive even divisor of $n-1$ and set
\[
 d=\frac{n-1}{m},\qquad H=u^m+v^m,\qquad W=H^d.
\]
Consider the vector field
\[
 \X=\lambda(1-W)\E-
 \frac{u^2+v^2}{n-1}(W_v\partial_u-W_u\partial_v).
\]
Since $W$ is homogeneous of degree $n-1$, the nonlinear
part of $\X$ is homogeneous of degree $n$. By Euler's identity,
$uW_u+vW_v=(n-1)W$, and hence
\begin{align*}
 \dot W
 &=\lambda(1-W)(uW_u+vW_v)
 =(n-1)\lambda W(1-W),\\
 \dot\theta
 &=\frac{uW_u+vW_v}{n-1}
 =W>0\qquad\text{for }(u,v)\neq(0,0).
\end{align*}
Thus the smooth oval $H=1$, equivalently $W=1$, is a
periodic orbit.
On the periodic orbit $H=1$, setting $s=v/u$ for $u\neq0$
gives
\[
 u^{n-1}=  (1+s^m)^{-d}.
\]
{By Lemma~\ref{reduction}, the rational function $R(s)=(1+s^m)^{-d}$ satisfies~\eqref{rational} on an open interval and hence identically in $\R(s)$. Recall that $\delta$ is the greatest common divisor of the multiplicities of all finite complex zeros and poles of $R$. Since $1+s^m$ has only simple zeros, $R$ has no finite zeros and all its finite poles have order $d$. Thus $\delta=d$, and Proposition~\ref{prop:alc-degree} gives $ \deg\gamma= ( n-1) d^{-1} =m. $ }

\medskip
\noindent\textit{Even degrees greater than $n-1$.} 
Set $\ell=(n-1)/2$ and fix $k\in\Z_{+}$. Choose $a>b>0$ and $c$ such that $\lambda c<0$. Let $F_k$ and $G$ be as in~\eqref{normal}, and let $A_{2k}$ be the positive definite homogeneous polynomial given by Lemma~\ref{lem:cubic-construction}.

Set $\mathcal{J}=-v\partial_u+u\partial_v$, and consider
\[
 \X=\lambda\E+(u^2+v^2)^{\ell-1}
 \bigl(F_k\E+\ell G\mathcal{J}\bigr).
\]
The nonlinear part of $\X$ is homogeneous of degree $2(\ell-1)+3=n$.
For $\ell>1$, the nonlinear components of $\X$ share the factor
$(u^2+v^2)^{\ell-1}$.

In polar coordinates, we have
\[
 \E=r\partial_r,\qquad \mathcal{J}=\partial_\theta,
\]
and
\[
 F_k=r^2(c-kb\sin2\theta),\qquad
 G=r^2(a+b\cos2\theta).
\]
Setting $\rho=r^{n-1}$, we obtain
\[
 {\dot r}={r}\big(\lambda+\rho(c-kb\sin2\theta)\big),\qquad
 \dot\theta=\ell\rho(a+b\cos2\theta)>0\quad (r>0).
\]
Since $n-1=2\ell$, we have
\[
 \rho'=\frac{\dot\rho}{\dot\theta}
 =\frac{2(c-kb\sin2\theta)\rho+2\lambda}
 {a+b\cos2\theta}.
\]
Thus $\rho$ satisfies the same equation as $T_k$ in
Lemma~\ref{lem:cubic-irreducibility}, namely,
\[
 (a+b\cos2\theta)\rho'
 =2(c-kb\sin2\theta)\rho+2\lambda.
\]
By Lemma~\ref{lem:cubic-irreducibility}, the positive periodic
function $T_k(\theta)=A_{2k}(\cos\theta,\sin\theta)$ solves
this equation. Thus $r^{n-1}=T_k(\theta)$ defines a periodic
orbit whose equation away from the origin is
\[
 (u^2+v^2)^{\ell+k}=A_{2k}(u,v).
\]
For $u\neq0$, we have
\[
 u^{n-1}=\frac{A_{2k}(1,s)}{(1+s^2)^{\ell+k}},
 \qquad s=\frac vu.
\]
As above, the rational function on the right
satisfies~\eqref{rational}. The fraction is in the lowest terms
by~\eqref{cubic-AU-coprime}, and its numerator has degree $2k$
since $A_{2k}(0,1)>0$. Proposition~\ref{prop:alc-degree}
therefore gives $\deg\gamma=n-1+2k$.
\end{proof}

\begin{remark}
In the first construction, the degree of the limit cycle can also be determined directly by Eisenstein's criterion$~\cite{DF-2004}$. Since $v^m-1$ has a simple zero at $v=1$, the polynomial $u^m+v^m-1$ is Eisenstein at $v-1$ in $\C[v][u]$. Hence it is irreducible over $\C$, and $\deg\gamma=m$.
\end{remark}

	\section{Some examples}\label{sec-examples}

    In this section, we illustrate the general algebraicity criterion and the cubic classification with several examples. The subscript in $\mathcal X_j$ and the superscript in $\Phi^{(j)}$ refer to the example number $j$.

\begin{example}
\normalfont
By Theorem~\ref{cubic}, the algebraic limit cycle of \eqref{normal} has degree two precisely when $k=0$. In this case \eqref{construction} gives $A_0=-\lambda/c$, so the cycle is the circle $u^2+v^2=-\lambda/c$ in the normal coordinates and an ellipse centered at the origin in the original coordinates. On the circle, the angular velocity $\dot\theta=(-\lambda/c)(a+b\cos 2\theta)$ is nonconstant if $b>0$.

For $\lambda=-1$, $a=c=1$, and $b=k=0$, the normal form~\eqref{normal} recovers the system studied in~\cite{BLS-2013-JDE,CV-2021-EJQTDE},
\[
 \dot u=-u+(u-v)(u^2+v^2),\qquad
 \dot v=-v+(u+v)(u^2+v^2).
\]
Its limit cycle is the unit circle. For a construction of the unit circle in arbitrary odd degree, see~\cite[Theorem~2]{VC-2023-SEMI}.
\end{example}

\begin{example}
\normalfont
For $k=1$, solving the three equations in~\eqref{linear-A} gives
\begin{equation}\label{A2-formula}
 A_2(u,v)=-\frac{\lambda}{c(c^2+a^2-b^2)}
 \bigl[(a^2+c^2+ab)u^2+2bcuv+(a^2+c^2-ab)v^2\bigr].
\end{equation}
By Lemma~\ref{lem:cubic-construction}, this quadratic form is positive definite, which can also be verified directly under the conditions $a>b\ge 0$ and $\lambda c<0$.

For $\lambda=-1$, $c=1$, $a=2$, and $b=1$, \eqref{A2-formula} gives $A_2=(7u^2+2uv+3v^2)/4$. The unique limit cycle is unstable and consists of the nonzero real points of
\[
 4(u^2+v^2)^2=7u^2+2uv+3v^2.
\]

A different choice of parameters gives a counterexample to the nonalgebraicity assertion in \cite[Theorem~2.1(H2)]{BB-2016-SUBBM}. Take $\lambda=1$, $c=-2$, $a=2$, $b=k=1$ and set $(u,v)=(x,-y)$. Then system~\eqref{normal} becomes
\[
 \begin{aligned}
 \dot x&=x-2x^3+5x^2y-2xy^2+y^3,\\
 \dot y&=y-3x^3-2x^2y+xy^2-2y^3.
 \end{aligned}
\]
In the notation of~\cite{BB-2016-SUBBM}, we have
\[
 (a,b,c,n,s,u,v,w)=(-2,5,-2,1,-3,-2,1,-2).
\]
The left-hand sides of both inequalities in (H1) of~\cite{BB-2016-SUBBM} equal $-8$. Denote by $\widehat f$ and $\widehat g$ the angular functions defined in~\cite[p.~78]{BB-2016-SUBBM}. In the coordinates $(x,y)$, we have
\[
    \widehat f(\theta)=8f(\theta)=-16+8\sin 2\theta,
    \qquad
    \widehat g(\theta)=8g(\theta)=-16-8\cos 2\theta,
\]
where $f$ and $g$ are given by~\eqref{fg-def}. Both functions are nonconstant. Nevertheless, by~\eqref{A2-formula} and Theorem~\ref{cubic}, the unique limit cycle is the oval of the irreducible quartic
\[
    7(x^2+y^2)^2=5x^2+2xy+3y^2.
\]
Its polar equation is
\[
    \rho=r^2=\frac{4+\cos 2\theta+\sin 2\theta}{7}>0.
\]
Direct substitution gives
\[
    \widehat g(\theta)\rho'
    -2\widehat f(\theta)\rho=16,
\]
which is precisely equation~(2.3) in~\cite{BB-2016-SUBBM}.
\end{example}

\begin{example}
\normalfont
Consider the cubic system
\[
 \dot x=-2x+2x^3-4y^3,\qquad
 \dot y=-2y+2x^3+3x^2y+6xy^2+y^3.
\] 
In the slope coordinate $s=y/x$, we have
\[
 p(s)=2-4s^3,\qquad h(s)=(1+s^2)(2+s+4s^2).
\]
Here
\[
 g(\theta)=2\cos^2\theta+\cos\theta\sin\theta+4\sin^2\theta>0,
\]
so the hypotheses of Theorem~\ref{finite} hold. To apply Theorem~\ref{finite}, we write
\[
 \frac{2p(s)}{h(s)}
 =-\frac{4s}{1+s^2}+\frac{4(2s+1)}{4s^2+s+2}.
\]
The residues at $\pm i$ are $-2$, whereas those at the other two poles have real part $1$. Thus only $\alpha=\pm i$ give positive integers $j_\alpha$, both equal to $2$. 
{By~\eqref{eq:universal-D}, we have $D=(1+s^2)^2$ and $d=4$. Thus, by Theorem~\ref{finite}, the numerator $N$ in~\eqref{eq:rational-ND} satisfies $\deg N\leq d-(n-1)=2$. Since $2p+hD'/D=4(1+2s)(1+s^2)$, dividing \eqref{finite-equation} by $1+s^2$ gives
\[
 (2+s+4s^2)N'-4(1+2s)N=-4(1+s^2).
\]
Substituting $N=c_0+c_1s+c_2s^2$ and comparing the coefficients of $1$, $s$ and $s^2$, we obtain
\[
 2c_0-c_1=2,\qquad
 8c_0+3c_1-4c_2=0,\qquad
 2c_1+c_2=2.
\]
Solving this linear system gives $(c_0,c_1,c_2)=(1,0,2)$. }
Hence
\[
 R(s)=\frac{1+2s^2}{(1+s^2)^2}
\]
satisfies $hR'-2pR=-4$. Since $R(0)=1>0$, Corollary~\ref{no-prior}(iii) gives an algebraic limit cycle. Homogenizing the numerator and denominator of $R$ as in Theorem~\ref{general}, we obtain the equation
\[
 \Phi^{(3)}(x,y):=(x^2+y^2)^2-x^2-2y^2=0,
 \qquad (x,y)\ne(0,0)
\]
that the algebraic limit cycle satisfies.
In polar coordinates the cycle is $r^2=\cos^2\theta+2\sin^2\theta$, and direct differentiation gives
\[
 \X_3\Phi^{(3)}
 =(-4+8x^2+8xy+4y^2)\Phi^{(3)}.
\]
The reduced denominator $(1+s^2)^2$ gives $k=1$ in Lemma~\ref{lem:cubic-denominator}. By Theorem~\ref{cubic}, the cycle therefore has degree exactly four. In particular, it is not an ellipse.
\end{example}

\begin{example}
\normalfont
Fix $a=2$, $b=c=1$, and $\lambda=-1$. For each integer $k\geq0$, the normal form~\eqref{normal} becomes
\[
 \dot u=-u+u^3-(2k+3)u^2v+uv^2-v^3,\qquad
 \dot v=-v+3u^3+u^2v+(1-2k)uv^2+v^3.
\]
By Theorem~\ref{cubic}, each system has a unique hyperbolic algebraic limit cycle of degree $2k+2$. This family realizes all the degrees in the corollary following Theorem~\ref{cubic}.

For example, when $k=2$, solving~\eqref{linear-A} gives the coefficients of $A_4$ with common denominator $13$. Substituting $A_4$ into $(u^2+v^2)^3=A_4(u,v)$ and multiplying both sides by $13$ gives the sextic equation
\[
 \Phi^{(4)}(u,v):=
 13(u^2+v^2)^3
 -2\left(23u^4+11u^3v+19u^2v^2+5uv^3+4v^4\right)=0.
\]
Its nonzero real points form the algebraic limit cycle, and its cofactor is $6(u^2+v^2)-24uv-4$.
\end{example}

\begin{example}
\normalfont
Consider the cubic system
\[
 \begin{aligned}
 \dot x&=-x+x(3x^2+y^2)-y(x^2+y^2),\\
 \dot y&=-y+y(3x^2+y^2)+x(x^2+y^2).
 \end{aligned}
\]
In polar coordinates, it becomes
\[
 \dot r=-r+(2+\cos2\theta)r^3,\qquad \dot\theta=r^2.
\]
Thus $g\equiv1$, $\sigma=1$ and
\[
 I=\int_0^{2\pi}(2+\cos2\theta)\,d\theta=4\pi.
\]
Since $\lambda\sigma I=-4\pi<0$, Proposition~\ref{dynamics} implies that the system has a unique limit cycle, which is hyperbolic and unstable.

To determine whether this limit cycle is algebraic, we apply Theorem~\ref{finite}. The slope equation is $hR'-2pR=-2$, where
\[
 p(s)=3-s+s^2-s^3,\qquad h(s)=(1+s^2)^2.
\]
The only zeros of $h$ are $s=\pm i$, with multiplicities $\nu_i=\nu_{-i}=2$. Since $p(\pm i)=2\neq0$, we have $\ord_{\pm i}p=0<1=\nu_{\pm i}-1$. By the definition of $K_\alpha$ and~\eqref{eq:universal-D}, we obtain
\[
 K_{\pm i}=\nu_{\pm i}-1=1,\qquad
 D(s)=1+s^2,\qquad d=2.
\]
As $\deg N\leq d-(n-1)=0$, any real rational solution must be of the form
\[
 R(s)=\frac{C}{1+s^2},\qquad C\in\R.
\]
Using
\[
 2p+\frac{hD'}{D}
 =2(3-s+s^2-s^3)+2s(1+s^2)
 =2(3+s^2),
\]
we reduce~\eqref{finite-equation} to
\[
 C(3+s^2)=1+s^2.
\]
Comparing the constant and quadratic terms gives $3C=1$ and $C=1$, respectively. These conditions are incompatible, so the slope equation has no real rational solution. By Theorem~\ref{finite}, the limit cycle is nonalgebraic.
\end{example}

\begin{example}\label{example-6}
\normalfont
Taking $\lambda=1$, $c=-1$, $a=2$, $b=1$, and $k=1$ in \eqref{normal} gives the cubic system
\[
 \dot u=u-u^3-5u^2v-uv^2-v^3,\qquad
 \dot v=v+3u^3-u^2v-uv^2-v^3.
\]
By Theorem~\ref{cubic}, this system has a unique hyperbolic limit cycle, which is stable by Proposition~\ref{dynamics} since $\lambda=1$. By~\eqref{A2-formula}, it consists of the nonzero real points of the quartic
\[
 \Phi^{(6)}(u,v):=4(u^2+v^2)^2-7u^2+2uv-3v^2=0.
\]
Its cofactor identity is
$\X_6\Phi^{(6)}=\left(2-4(u+v)^2\right)\Phi^{(6)}$.

By Theorem~\ref{cubic}, $\Phi^{(6)}$ is irreducible over $\C$, so the limit cycle has degree four. This gives a counterexample to the degree-two assertion in~\cite[Proposition~1]{VC-2020-SEMI}, \cite[Theorem~2.1(7)]{CV-2021-EJQTDE}, and \cite[Theorem~1(6)]{VC-2023-SEMI}.

In polar coordinates, setting $\rho=r^2$ in $\Phi^{(6)}=0$ gives
\[
 \rho(4\rho-5-2\cos2\theta+\sin2\theta)=0.
\]
The zero root corresponds to the origin, while the positive root
\[
 \rho(\theta)=\frac{5+2\cos2\theta-\sin2\theta}{4}
 \geq\frac{5-\sqrt{5}}{4}>0
\]
defines the limit cycle. Thus the origin is an isolated real point of the irreducible quartic $\Phi^{(6)}=0$.

The normalization of the constant term to one used in~\cite[pp.~3--4]{CV-2021-EJQTDE} and~\cite{VC-2020-SEMI} is impossible in this example. As noted in the introduction, every polynomial vanishing on the limit cycle is divisible by the irreducible quartic $\Phi^{(6)}$. Since $\Phi^{(6)}(0,0)=0$, every such polynomial has zero constant term. This also explains why the radial polynomial has a zero at $\rho=0$. Even when the constant term can be normalized to one, the radial polynomial may have a negative zero, as Example~\ref{ex:alc-gap} below shows for $n=5$.

The proof of~\cite[Theorem~1(6)]{VC-2023-SEMI} assumes that every root of the radial polynomial in $R=r^2$ arises from a solution of equation~(7) in that paper. Here $n=3$, so $R=\rho=r^2$, and the equation becomes
\[
 \frac{d\rho}{d\theta}
 =\frac{2-2(1+\sin2\theta)\rho}{2+\cos2\theta}.
\]
The root branch $R(\theta)\equiv 0$ corresponds to the origin, where the polar angle is undefined. Moreover, substituting $\rho\equiv 0$ into this differential equation gives zero on the left-hand side and $2/(2+\cos 2\theta)>0$ on the right-hand side.

This system also lies outside the normal form proposed in~\cite[Proposition~2]{VC-2020-SEMI} and \cite[Proposition~2.3]{CV-2021-EJQTDE}. Indeed, let $\xi=(u,v)^T$ and $\mathbf{P}_3=(P_3,Q_3)^T$, and consider the binary quartic
\[
 H_4(\xi)=\det(\xi,\mathbf{P}_3(\xi))=uQ_3-vP_3.
\]
Under an invertible real linear change of variables $\xi=Lw$, the corresponding quartic becomes
\[
 \widetilde H_4(w)
 =\det\bigl(w,L^{-1}\mathbf{P}_3(Lw)\bigr)
 =\frac{1}{\det L}H_4(Lw).
\]
A nonzero constant rescaling of time merely multiplies this quartic by a nonzero constant. Thus both transformations preserve the multiplicities of its zeros in $\mathbb{CP}^1$. In the present example,
\[
 H_4(u,v)=(u^2+v^2)(3u^2+v^2)
\]
has four distinct projective zeros, whereas the corresponding quartic in the proposed normal form is $\alpha(u^2+v^2)^2$, with two double zeros. Hence no such transformations can reduce this system to the proposed normal form.

The same argument applies more generally to system~\eqref{normal} with parameters satisfying~\eqref{parameters}. Indeed,
\[
 uQ_3-vP_3=(u^2+v^2)\bigl((a+b)u^2+(a-b)v^2\bigr).
\]
For $b=0$, this quartic reduces to $a(u^2+v^2)^2$. For $b>0$, the two quadratic factors have no common zero in $\mathbb{CP}^1$, so the quartic has four distinct zeros. Hence no system~\eqref{normal} with $b>0$ can be transformed into the normal form proposed in~\cite[Proposition~2]{VC-2020-SEMI} and~\cite[Proposition~2.3]{CV-2021-EJQTDE} by an invertible real linear change of coordinates and a constant rescaling of time.

To compare these two cases with the classification in~\cite[Proposition~6.3]{ACL-2026-MC}, set $\omega=\sqrt{a^2-b^2}$ and make the change of variables $u=px$, $v=qy$, where $p,q>0$ satisfy
\[
 p^4=\frac{1}{\omega(a+b)},\qquad
 q^4=\frac{1}{\omega(a-b)}.
\]
Since $pq=1/\omega$, the transformed angular quartic is
\[
 \frac{(p^2x^2+q^2y^2)
 ((a+b)p^2x^2+(a-b)q^2y^2)}{pq}
 =x^4+\frac{2a}{\omega}x^2y^2+y^4.
\]
For $b>0$, the transformed system corresponds to case~(II) of~\cite[Proposition~6.3]{ACL-2026-MC}, with
\[
    \widetilde{\lambda}=\lambda,\qquad
    \alpha=1,\qquad
    \mu=\frac{a}{3\omega}>\frac13,
\]
and
\[
    p_1=cp^2,\qquad
    p_2=-\frac{(2k+1)b}{\omega},\qquad
    p_3=cq^2.
\]
For $b=0$, the angular quartic reduces to $(x^2+y^2)^2$, and the transformed system corresponds to case~(VI), with
\[
    \widetilde{\lambda}=\lambda,\qquad
    \alpha=1,\qquad
    p_1=p_3=\frac{c}{a},\qquad p_2=0.
\]
\end{example}

\begin{example}\label{ex:alc-gap}
\normalfont
The quartic oval $x^4+y^4=1$ occurs as a limit cycle of system~\eqref{sys} for both $n=5$ and $n=13$, whereas no quartic limit cycle is possible for $n=7$.

Let $H=x^4+y^4$. For $\lambda=1$ and $n=4d+1$ with $d\in\{1,3\}$, the first construction in the proof of Theorem~\ref{thm:alc-degrees} gives
\[
 \dot x=x(1-H^d)-(x^2+y^2)H^{d-1}y^3,\qquad
 \dot y=y(1-H^d)+(x^2+y^2)H^{d-1}x^3.
\]
Since
\[
 \dot H=4H(1-H^d),\qquad \dot\theta=H^d>0
 \quad\text{for }(x,y)\neq(0,0),
\]
the oval $H=1$ is the unique limit cycle and is hyperbolic and attracting. On this oval, setting $s=y/x$ for $x\neq0$ gives
\[
 x^{n-1}= {(1+s^4)^{-d}}.
\]
The corresponding rational solution has four poles of order $d$ and no finite zeros. Thus $\delta=d$, and Proposition~\ref{prop:alc-degree} yields
\[
 \deg\gamma=(n-1)d^{-1}=4.
\]
In particular, for $n=13$, the invariant algebraic curve $H^3-1=0$ has degree twelve, but only the irreducible factor $H-1$ vanishes on the cycle.

For $n=5$, the defining polynomial $1-H$ has constant term one. In the radial variable $R=r^2$ used in~\cite{CV-2021-EJQTDE}, the equation defining the curve becomes
\[
 1-(\cos^4\theta+\sin^4\theta)R^2=0,
\]
with roots
\[
 R=\pm(\cos^4\theta+\sin^4\theta)^{-1/2}.
\]
Only the positive root corresponds to a real radius, but both roots give the same value of $\rho=R^2$. Thus uniqueness of the periodic solution for $\rho$ does not imply uniqueness of the real zero of the radial polynomial.

For $n=7$, Theorem~\ref{thm:alc-degrees} excludes quartic limit cycles since $4\nmid6$. An algebraic limit cycle of degree eight, however, can be obtained by applying the second construction in the proof of the same theorem to Example~\ref{example-6} with $\ell=3$. The resulting system is
\[
 \X_7=\bigl(1-(x^2+y^2)^2(x+y)^2\bigr)\E
    +3(x^2+y^2)^2(3x^2+y^2)\mathcal{J},
\]
where $\mathcal{J}=-y\partial_x+x\partial_y$. Its unique limit cycle consists of the nonzero real points of the irreducible curve of degree eight
\[
 4(x^2+y^2)^4-7x^2+2xy-3y^2=0.
\]
\end{example}

	\section*{Data availability}
    No data were used for the research described in this article.
	
	\section*{Acknowledgements}

    This research is partially supported by the National Key R\&D Program of China (Grant No. 2022YFA1005900).

    The first two authors are supported by NSFC (Nos. 12322109 and 12571190), Hunan Basic Science Research Center for Mathematical Analysis (2024JC2002), Science and Technology Innovation Program of Hunan Province (No. 2023RC3040) and the Fundamental Research Funds for the Central Universities of Central South University. The third author is partly supported by NSFC (No. 12471169).

    \section*{Declaration of Generative AI Use}

    We used ChatGPT (OpenAI) and DeepSeek to assist with translation, grammar correction, mathematical exposition, and proof development. We carefully reviewed and revised all AI-assisted content and independently verified the mathematical arguments and proofs. We take full responsibility for the accuracy, integrity, and originality of this work.

\end{document}